\documentclass[onefignum,onetabnum]{siamonline250211}

\usepackage{lipsum}
\usepackage{amsfonts}
\usepackage{graphicx}
\usepackage{epstopdf}
\usepackage{algorithmic}
\ifpdf
  \DeclareGraphicsExtensions{.eps,.pdf,.png,.jpg}
\else
  \DeclareGraphicsExtensions{.eps}
\fi

\usepackage{enumitem}
\setlist[enumerate]{leftmargin=.5in}
\setlist[itemize]{leftmargin=.5in}

\newsiamremark{remark}{Remark}
\newsiamremark{example}{Example}
\newsiamremark{hypothesis}{Hypothesis}
\crefname{hypothesis}{Hypothesis}{Hypotheses}
\newsiamthm{claim}{Claim}
\newsiamremark{fact}{Fact}
\crefname{fact}{Fact}{Facts}

\headers{Mode speciation in Diffusion Models}{P. Causin, A. Marta}

\title{
Density speciation events in Diffusion Models: \\ [1mm]
Hessian critical directions and modal leverage}

\author{Paola Causin \and Alessio Marta\thanks{Department of  Mathematics, University of Milan, Milan, Italy 
  (\email{paola.causin, alessio.marta@unimi.it}).}
}

\usepackage{amsopn}

\newcommand{\ip}[2]{\langle #1,\, #2\rangle}

\usepackage[normalem]{ulem} 
\usepackage{xcolor}

\usepackage{longtable}
\usepackage{pdflscape}

\ifpdf
\hypersetup{
  pdftitle={Density speciation events in Diffusion Models},
  pdfauthor={P. Causin, A. Marta}
}
\fi

\usepackage{fontawesome5}

\usepackage{booktabs}

\begin{document}

\maketitle

\begin{abstract}
We investigate the
local mechanisms underlying speciation events in generative diffusion models. We consider data
distributions composed by a mixture of class components and focus on the atomistic speciation event
which involves two classes at a time (active pair).
This situation may correspond either to speciation between a two component mixtures but also to more complex scenarios with multi-components or  
two subpopulations within
the same class in a hierarchical structure. We show that the remaining components can be treated as remote masses
whose effect can be analyzed perturbatively.
For a two-component Gaussian mixture, we show that every critical point of
the evolving density lies on a ridgeline. 
Taking inspiration from this result, we extend the Hessian analysis to general
two-component distributions.  
We show that at a degeneracy, the kernel direction (soft direction) is tangent to the ridgeline. We also derive a first-order
formula for the shift in a fold speciation time under score perturbations,
showing that the leading effect depends on the perturbation projection
onto the soft direction, which does not need to align with the Fisher direction.
\end{abstract}

\begin{keywords}
  Generative diffusion models, density-mode bifurcations, ridgeline reduction, classifier Fisher information, score perturbations 
\end{keywords}

\begin{MSCcodes}
37G10,
58K05, 68T07, 60J60, 60H10, 62E10
\end{MSCcodes}

\section{Introduction}\label{sec:introduction}

Diffusion models (DMs) are generative models that approximate a data distribution by learning a reverse-time stochastic process that progressively transforms noise into data samples via a trained neural network~\cite{sohl2015deep,Song2019,Ho2020,Song2021}. Many real-world data distributions also exhibit a hierarchical structure, in which broad classes are progressively refined into more specific subclasses. This raises the question of how such structure emerges along the reverse diffusion process.
Indeed, the structure of a data distribution is not necessarily revealed all at
once during the reverse evolution of a diffusion model. A generated
sample may first become associated with a broad group of classes (a cluster) and
only later resolve into a more specific class.
In turn, 
individual classes may further separate into feature-defined subclusters.

\medskip

\noindent This hierarchical
picture has been studied through phase transitions in diffusion models mainly via
approaches borrowed from statistical mechanics,
where the organization of the data is described at a global or
high-dimensional level~\cite{SclocchiPhase2025,SclocchiProbing2025,Achilli2026,Biroli2024}. Here we adopt a complementary perspective, continuing the research on speciation in diffusion models developed in our previous work~\cite{martacausin2026}
and our correlated research~\cite{CausinMarta2026}. We focus on a local, finite-dimensional description of speciation events and on the role of the ridgeline in reducing their analysis, and
we address the questions: at finite dimension, how does the
set of critical points of the evolving density change as the diffusion
time varies? How can we leverage this mechanism in the most efficient manner?

\medskip

\noindent Let $p_t$ denote the density obtained by applying an
Ornstein--Uhlenbeck diffusion to a data distribution $p_0$, and let
$S_t=\nabla\log p_t$ be its score. We call a \emph{density-mode
speciation event} a bifurcation in the zero set of $S_t$, that is, an
event at which critical points of $p_t$ are created or annihilated.
We model the data distribution as a mixture of class-conditional components. Although the mixture may contain many components, we mainly focus on a two-component model since it is the essential atomistic structure able to 
describe the local structure of a speciation event. When the remaining components are sufficiently separated, they can be treated as remote masses that perturb the dynamics of an active pair.
Our analysis begins with a decomposition of the Hessian of the
log-density, which for a two-component mixture separates into a
negative within-class contribution and a rank-one positive contribution
associated with the variation between the two class-conditioned scores.
When the components are Gaussian, this structure implies that the Hessian has at
most one non-negative eigenvalue. Thus any loss of non-degeneracy occurs
along a single direction, which we call the \emph{soft direction}: this term derives from the fact that, near a bifurcation, the restoring force toward equilibrium along the soft direction is weakened as the associated eigenvalue approaches zero, 
similarly to a softened spring~\cite{Ryvkine2004}.
The resulting
rank-one structure is the basis for reducing the critical-point
analysis to a scalar problem.
For general two-class
distributions, the rank-one between-class contribution to the Hessian
still identifies a candidate soft direction, provided the corresponding
within-class matrix is positive definite.

\medskip

\noindent Namely, for Gaussian components, we use the ridgeline associated with
weighted sums of their log-densities. At each mixture weight
$\gamma\in[0,1]$, the ridgeline point $\xi_t(\gamma)$ is the unique
stationary point of the corresponding weighted log-density. Every
critical point of the mixture lies on this curve. Moreover, a critical
point $x_*=\xi_t(\gamma_*)$ is characterized by a scalar consistency
condition between $\gamma_*$ and the posterior class probability at
$\xi_t(\gamma_*)$. The derivative of the resulting reduced function
determines the type of the critical point, and its vanishing is
equivalent to degeneracy of the Hessian. At a degenerate point, the
kernel of the Hessian is tangent to the ridgeline. 

\medskip

\noindent
Equipped with this structure, we can study how a score perturbation affects a fold speciation event.
A first-order formula for the
change in speciation time is derived, which leading term depends only on the
projection of the perturbation onto the soft direction. The direction
of maximal modal leverage can therefore differ from the Fisher
direction, which is determined by the gradient of the class log-odds.
We quantify this discrepancy through a Fisher--soft misalignment angle
and give a lower bound in terms of the conditioning of the
within-class matrix.
We apply this concept to a mixture with
additional classes, where we treat the active pair involved in a local split
and regard the remaining components as a perturbation. This gives a
first-order estimate of how remote mass shifts the speciation time.

\medskip

\noindent The paper is organized as follows. \Cref{sec:dataandOU} introduces the distributions we deal with and briefly presents the noising diffusion
process we consider. \Cref{sec:mixstructure}
introduces the concept of mode speciation and derives the relevant relations between 
the score and Hessian and the class-conditioned
quantities used throughout. \Cref{sec:Gaussianpair} develops the ridgeline reduction
for two Gaussian components and studies the nature of its critical
points. \Cref{sec:general} extends the discussion on the Hessian structure to general two-class
distributions and derives the modal-leverage formula for fold
bifurcations. \Cref{sec:pertur} analyzes via the ridgeline reduction the effect of score perturbations and how to leverage them to steer the process;  \Cref{sec:remote} treats remote mixture components as
perturbations of an active pair. \Cref{sec:experiments} presents the numerical
experiments on the Fashion-MNIST dataset and \Cref{sec:conclusions} draws the conclusions of the work.

\smallskip 
\noindent The codes that reproduce the numerical experiments are available in the repository accompanying this paper (\url{https://github.com/alessiomarta/density_speciation_diffusion_models}).

\section{Data model and diffusion dynamics}
\label{sec:dataandOU}

\subsection{Data distribution}
We suppose to work with clustered data ~\cite{iguchi2026diffusion}, meaning that data are drawn from a $K$--component mixture of the form $p_0(x)= \sum_\kappa^K \pi_\kappa p_0(x\mid \kappa)$, 
with weights $\pi_\kappa > 0$ such that $\sum_\kappa \pi_\kappa = 1$, and 
conditional distributions $p_0(x\mid \kappa)$ with finite first and second moments. 

The case when the components are Gaussians 
$p_0(x\mid \kappa)= \mathcal{N}(x;m^\kappa,\Sigma^\kappa)$ will serve
as a guideline 
to deal with generic components.

\subsection{Forward and reverse diffusion processes}

Data drawn from the initial distribution are noised via the forward Ornstein--Uhlenbeck (OU) process
\begin{equation}\label{eq:OU}
  dX_t=- X_t\,dt+\sqrt{2}\,dW_t,\qquad X_0\sim p_0,
\end{equation}
with $t \in (0,T]$ and $W_t$ Brownian motion. 
Setting $\alpha_t=e^{-t}$ and $\sigma^2_t= (1-\alpha_t^2)$, the OU trajectories evolve as 
\begin{equation}\label{eq:OUsol}
  X_t=\alpha_tX_0+\sigma_t Z,\qquad Z\sim\mathcal N(0,\mathbb I).
\end{equation}
and the corresponding density $p_t=\operatorname{law}(X_t)$ is given by the smooth function~\cite{Pavliotis14}:
\begin{equation}\label{eq:pt_gaussian_convolution}
p_t(x) = \int p_0(x) \mathcal{N}(x;\alpha_t y, \sigma_t^2 \mathbb{I}) dy.
\end{equation}

\medskip

\noindent Under mild integrability conditions on $p_0$, the forward OU-SDE admits a time reverse process (R-SDE)
$Y_\tau=X_{T-\tau}$~\cite{anderson1982reverse} 
\begin{equation}\label{eq:RSDE}
  dY_\tau=\bigl[Y_\tau+2\nabla_x\log p_{T-\tau}(Y_\tau)\bigr]d\tau+\sqrt{2}\,d\overline W_\tau,
  \qquad Y_0\sim p_T,
\end{equation}
with $\tau=T-t$ and $\overline W_\tau$ another Brownian motion.

\section{Analytical structure of noised mixtures: posterior-dependent decompositions}
\label{sec:mixstructure}
We study the critical points of the noised density by relating them to degenerate directions. Let $S_t(x):=\nabla_x \log p_t(x)$  be the score of the noised marginal, which drives the sampling procedure in the R-SDE~\cref{eq:RSDE}.  
The zeros of $S_t$ represent the critical points of $\log p_t$ and, at the same time, of $p_t$.
Indeed, at a critical point of $p_t$, its Hessian matrix and $H_t:=\nabla_x^2\log p_t(x)$ share the same signature and the nature of the critical points of the density and log--density is the same~\cite{martacausin2026}.

\smallskip

\noindent We start providing a definition of
a density mode, a central notion of this work.
\begin{definition} [Density mode]
    A \textit{mode} of $p_t$ is a point of local maximum of the probability density. 

\end{definition}     
The idea we pursue is that in the mixture setting the denoising procedure can be viewed as a dynamical Bayesian classification~\cite{Achilli2026, iguchi2026diffusion}.
We introduce the class posterior, 
i.e. the conditional probability of the
label taking value $\kappa$ given the state $X_t=x$
\begin{equation}\label{eq:class_posteriors}
\gamma^\kappa_t(x) :=  {p_t(\kappa \mid x )}= \pi_\kappa \dfrac{p_t(x\mid \kappa)}{p_t(x)},
\qquad \sum_\kappa\gamma_t^\kappa(x)=1
\end{equation}
where $\pi_\kappa$ are the prior weights, with $\sum_\kappa \pi_\kappa=1$, and $p_t(x \mid \kappa)$ is the distribution associated with class $\kappa$. 
We let $S_t^\kappa(x):=\nabla_x \log p_t(x \mid \kappa)$ be
the score obtained by evolving just the data in class~$\kappa$ with the same noising process~\cref{eq:OU} of the full mixture, and $H^{\kappa}_t(x):=
\nabla_x^2\log p_t(x\mid \kappa)$
be the component-wise Hessian. 

\begin{lemma}[Gradient of the class posterior]\label{lem:grad-posterior}
The gradient of the class posterior satisfies
\begin{equation}\label{eq:grad-posterior}
  \nabla_x \gamma_t^\kappa(x) = \gamma_t^\kappa(x)\,\bigl(S_t^\kappa(x) - S_t(x)\bigr)
\end{equation}
\end{lemma}
 \begin{proof}
Since $\pi_\kappa$ does not depend on $x$, taking the logarithm of \eqref{eq:class_posteriors} gives
$\log\gamma_t^\kappa = \log\pi_\kappa + \log p_t(\cdot\mid\kappa) - \log p_t$,
and differentiating in $x$ yields the claim by observing that
$\nabla_x \gamma=\gamma \nabla_x \log \gamma$.
\end{proof}
 
\begin{proposition}[Posterior--dependent score and Hessian decomposition]\label{prop:mixture-hessian}
The score and the Hessian admit the following decomposition
\begin{align}
  S_t(x) &= \sum_\kappa \gamma_t^\kappa(x)\, S_t^\kappa(x), \label{eq:score-decomp}\\
  H_t(x) &= \sum_\kappa \gamma_t^\kappa(x)\, H_t^\kappa(x)
           + \sum_\kappa \gamma_t^\kappa(x)\,\bigl(S_t^\kappa(x)-S_t(x)\bigr)\bigl(S_t^\kappa(x)-S_t(x)\bigr)^{\!\top}.
           \label{eq:hessian-decomp}
\end{align}
\end{proposition}
 
\begin{proof}
Identity \cref{eq:score-decomp} stems directly from the definition of $S_t^\kappa$ and~\cref{eq:class_posteriors}. Differentiating \cref{eq:score-decomp} with the product rule and using~\cref{lem:grad-posterior} gives
\begin{equation}
  H_t = \sum_\kappa \gamma_t^\kappa H_t^\kappa + \sum_\kappa S_t^\kappa \bigl(\nabla_x\gamma_t^\kappa\bigr)^{\!\top}
      = \sum_\kappa \gamma_t^\kappa H_t^\kappa + \sum_\kappa \gamma_t^\kappa\, S_t^\kappa \bigl(S_t^\kappa - S_t\bigr)^{\!\top}
\end{equation}
Since $\sum_\kappa\gamma_t^\kappa = 1$, \eqref{eq:score-decomp} gives
$\sum_\kappa \gamma_t^\kappa\,(S_t^\kappa - S_t)  = 0$, hence
$S_t\bigl(\sum_\kappa \gamma_t^\kappa (S_t^\kappa - S_t)\bigr)^{\!\top} = 0$,
which used in the relation above yields \eqref{eq:hessian-decomp}.
\end{proof}

In addition, for $t>0$, $x\in\mathbb{R}^n$ and every class $\kappa$, we define the moments
\begin{equation}\label{eq:posterior-moments}
\begin{aligned}
  m_t(x) &:= \mathbb{E}[X_0 \mid X_t = x], &\qquad
  m_t^\kappa(x) &:= \mathbb{E}[X_0 \mid X_t = x, \kappa],\\
  \Sigma_t(x) &:= \operatorname{Cov}[X_0 \mid X_t = x], &\qquad
  \Sigma_t^\kappa(x) &:= \operatorname{Cov}[X_0 \mid X_t = x, \kappa]
\end{aligned}
\end{equation}
where $\mathbb{E}[X_0\mid X_t=x,\kappa]$ is the denoiser restricted to class $\kappa$. 
 
\begin{lemma}[Tweedie representation]\label{lem:tweedie}
For every $t>0$ and $x\in\mathbb{R}^n$,
\begin{align}
  S_t(x) &= \frac{\alpha_t m_t(x) - x}{\sigma_t^2}, &
  S_t^\kappa(x) &= \frac{\alpha_t m_t^\kappa(x) - x}{\sigma_t^2}, \label{eq:tweedie-score}\\
  H_t(x) &= -\frac{1}{\sigma_t^2}\,\mathbb{I} + \frac{\alpha_t^2}{\sigma_t^4}\,\Sigma_t(x), &
  H_t^\kappa(x) &= -\frac{1}{\sigma_t^2}\,\mathbb{I} + \frac{\alpha_t^2}{\sigma_t^4}\,\Sigma_t^\kappa(x). \label{eq:tweedie-hessian}
\end{align}
\end{lemma}
\begin{proof}
Differentiate \cref{eq:pt_gaussian_convolution} twice under the integral sign (Tweedie's formula \cite{Robbins1956,Efron2011,Meng2021}); the component-wise identities follow in the same way from $p_t(x\mid \kappa)$.
\end{proof}
 
\begin{lemma}[Mixture decomposition of the posterior moments]\label{lem:denoiser-split}
For every $t>0$ and $x\in\mathbb{R}^n$,
\begin{align}
  m_t(x) &= \sum_\kappa \gamma_t^\kappa(x)\, m_t^\kappa(x), \label{eq:mean-split}\\
  \Sigma_t(x) &= \sum_\kappa \gamma_t^\kappa(x)\, \Sigma_t^\kappa(x)
              + \sum_\kappa \gamma_t^\kappa(x)\,\bigl(m_t^\kappa(x)-m_t(x)\bigr)\bigl(m_t^\kappa(x)-m_t(x)\bigr)^{\!\top}
              \label{eq:cov-split}
\end{align}
\end{lemma}
 \begin{proof}
The first identity is straightforward from~\cref{eq:score-decomp} and~\cref{eq:tweedie-score}.
For the second, we use \cref{eq:tweedie-hessian}
\begin{equation}
\begin{aligned}    
 & H_t = -\frac{1}{\sigma_t^2}\,\mathbb{I} + \frac{\alpha_t^2}{\sigma_t^4}\,\Sigma_t \qquad
  \sum_\kappa \gamma_t^\kappa H_t^\kappa
  = -\frac{1}{\sigma_t^2}\,\mathbb{I} + \frac{\alpha_t^2}{\sigma_t^4}\sum_\kappa \gamma_t^\kappa\,\Sigma_t^\kappa, \\
&   \sum_\kappa \gamma_t^\kappa\,(S_t^\kappa - S_t)(S_t^\kappa - S_t)^{\!\top}
  = \frac{\alpha_t^2}{\sigma_t^4}\sum_\kappa \gamma_t^\kappa\,(m_t^\kappa - m_t)(m_t^\kappa - m_t)^{\!\top}
\end{aligned}
\end{equation}
which, inserted into \cref{eq:hessian-decomp}, give \cref{eq:cov-split}.
\end{proof}
 
\begin{corollary}[Posterior reading of the score and Hessian]\label{cor:probreading}
Fix $t>0$ and $x\in\mathbb{R}^n$. Let $\mathbb{E}_{\gamma_t}$ and $\operatorname{Cov}_{\gamma_t}$ denote the expectation and the covariance with respect to the law $\gamma_t$. 
Then, the identities in~\cref{lem:denoiser-split} can be formulated as
\begin{equation}
\label{eq:probmcov}
m_t(x) = \mathbb{E}_{\gamma_t}[m_t^\kappa(x)], \qquad \Sigma_t(x) = \mathbb{E}_{\gamma_t}[\Sigma_t(x)^\kappa] + \operatorname{Cov}_{\gamma_t}[m_t^\kappa(x)]
\end{equation}
Moreover, the identities in \Cref{prop:mixture-hessian} can be expressed as 
\begin{equation}\label{eq:total-variance-score}
  S_t(x) = \mathbb{E}_{\gamma_t}\bigl[S_t^\kappa(x)\bigr],
  \quad
  H_t(x) = \mathbb{E}_{\gamma_t}\bigl[H_t^\kappa(x)\bigr] + \operatorname{Cov}_{\gamma_t}
  \bigl[S_t^\kappa(x)\bigr]
  = \mathbb{E}_{\gamma_t}\bigl[H_t^\kappa(x)\bigr] + \frac{\alpha_t^2}{\sigma_t^4}\operatorname{Cov}_{\gamma_t}[m_t^\kappa]
\end{equation}
\end{corollary}
\begin{proof}
Relations in~\cref{eq:probmcov} are the tower property and the law of total covariance for the conditional law of $X_0$ given $X_t=x$, conditioned further on the class $\kappa$. Relations in~\cref{eq:total-variance-score} immediately follow.
\end{proof}
 
\noindent According to the second in \cref{cor:probreading}, the Hessian $H_t$ splits into two terms: i) the \emph{within-class} term $\mathbb{E}_{\gamma_t}[H_t^\kappa]$, which is the curvature of the class-conditional log-densities, averaged over the classes; ii) the \emph{between-class} term
  $\operatorname{Cov}_{\gamma_t}[S_t^\kappa]$, 
  which measures how much the class denoisers disagree at $x$.

\subsection{Classifier Fisher information and Hessian kernel} 
 In this section we 
make precise the connection between the Hessian and the classifier  
 through the Fisher information 
\begin{equation}\label{eq:classifier-fisher}
  \mathcal{I}_t(x)
  := \mathbb{E}_{\gamma_t}\bigl[\nabla_x \log p_t(\kappa\mid x)\,\nabla_x \log p_t(\kappa\mid x)^{\!\top}\bigr]
  = \sum_\kappa \gamma_t^\kappa(x)\,\nabla_x \log\gamma_t^\kappa(x)\,\nabla_x \log\gamma_t^\kappa(x)^{\!\top}.
\end{equation}
This is the Fisher information of the family of label posteriors $\{p_t(\cdot\mid x)\}_{x\in\mathbb{R}^n}$, with $x$ in the role of the parameter. 

By~\cref{lem:grad-posterior}
we have that 
\begin{equation}\label{eq:fisher-between}
  \mathcal{I}_t(x)
  = \sum_\kappa \gamma_t^\kappa(x)\,\bigl(S_t^\kappa(x)-S_t(x)\bigr)\bigl(S_t^\kappa(x)-S_t(x)\bigr)^{\!\top},
\end{equation}
and we have the following results.
\begin{corollary}  
The Fisher information~\cref{eq:classifier-fisher} is such that $\operatorname{rank}\mathcal{I}_t(x)\le\min(K-1,n)$. 
\end{corollary}
\begin{proof}
The vectors $v_\kappa := S_t^\kappa(x)-S_t(x)$ satisfy  $\sum_\kappa\gamma_t^\kappa(x)\,v_\kappa = 0$ by \eqref{eq:score-decomp}. Since $\gamma_t^\kappa(x)>0$ for every $\kappa$, the $K$ vectors $v_\kappa$ are linearly dependent and span a subspace of dimension at most $K-1$, which contains the range of $\mathcal{I}_t(x)$. 
\end{proof}

\begin{corollary}[Hessian and Fisher information]
\label{cor:hessianfisher}
The Hessian of $\log p_t$ splits as
\begin{equation}\label{eq:hessian-fisher}
  H_t(x)
  = \sum_\kappa \gamma_t^\kappa(x)\,H_t^\kappa(x) + \mathcal{I}_t(x).
\end{equation}
\end{corollary}
\begin{proof}
The decomposition stems immediately from \cref{prop:mixture-hessian}.
\end{proof}
We are now in position to state a core result about the dimension
of the Hessian kernel.
\begin{proposition}
\label{prop:nonneg-eigs}
Let $t\in(0,T]$ and $x\in\mathbb{R}^n$, and assume
$W_t(x):=\sum_\kappa\gamma_t^\kappa(x)\,H_t^\kappa(x)\prec0$
(e.g.\ Gaussian or strictly log-concave components). Then $H_t(x)$ has at most $\min(K-1,n)$
non-negative eigenvalues, counted with multiplicity; in particular $\dim\ker H_t(x)\le K-1$.
\end{proposition}

\begin{proof}
If $K>n$, the claim is trivial since $H_t(x)$ has only $n$ eigenvalues. Assume then $K\le n$, so that
$N:=\ker\mathcal{I}_t(x)$ has dimension at least $n-(K-1) \ge1$. For $v\in N\setminus\{0\}$,
\begin{equation}
      v^{\!\top}H_t(x)\,v = v^{\!\top}W_t(x)\,v < 0 
\end{equation}
Suppose, by contradiction, that $H_t(x)$ has $K$ non-negative eigenvalues
$\mu_1,\dots,\mu_K$, with orthonormal eigenvectors $u_1,\dots,u_K$, and let
$V:=\operatorname{span}\{u_1,\dots,u_K\}$. For $v=\sum_i c_iu_i\in V$,
\[
  v^{\!\top}H_t(x)\,v=\sum_i\mu_i c_i^2\ge0 .
\]
Since $\dim V+\dim N\ge n+1$, the subspaces $V$ and $N$ share a vector $v\neq0$,
for which both inequalities hold, which is a contradiction.
\end{proof}

\subsection{Two-component mixtures}\label{sec:twocomp}
 The ``atomistic'' case of two-components
mixtures will be the object
of the next sections. 
In this case, the classifier posterior can be described by a single log-odds function. This reduces the Fisher information to a rank-one quantity and identifies a characteristic direction, which we use in the next subsection.
For $\kappa=\{-,+\}$, we introduce thus  the log-odds discriminant function
\begin{equation}\label{eq:log-odds}
  \ell_t(x) := \log\frac{\gamma_t^+(x)}{\gamma_t^-(x)},
\end{equation}
such that $\gamma_t^+ = (1+e^{-\ell_t})^{-1}$ and the level set $\{\ell_t=0\}=\{\gamma_t^\pm=\tfrac12\}$ is the decision boundary.
By~\cref{lem:grad-posterior} and \cref{eq:tweedie-score},
\begin{equation}    
 g_t(x):= \nabla_x\ell_t = S_t^+ - S_t^- = \frac{\alpha_t}{\sigma_t^2}\,\bigl(m_t^+ - m_t^-\bigr),
  \qquad
  \mathcal{I}_t(x) = \gamma_t^+(x)\gamma_t^-(x)g_t(x) g_t(x)^\top
  \label{eq:classgrad}
\end{equation}
Thus the class Fisher information has
rank one, it is directed along the normal to the level sets of the classifier, i.e.\ along the difference of the two class denoisers, and its magnitude $\gamma_t^+\gamma_t^-\le\tfrac14$ is largest on the decision boundary.
\begin{definition}
We call Fisher direction 
the unit normal to the level set of $\ell_t$ through $x$, 
direction 
of the classifier gradient
\begin{equation}\label{eq:fisher_direction}
\widehat d_t(x) := \dfrac{g_t(x)}{|g_t(x)|}
\end{equation}
\end{definition}
From~\cref{eq:classgrad} we also have
\begin{equation}\label{eq:decoFisher}
  \mathcal I_t(x)=\Lambda_t^2(x)\,\widehat d_t(x)\,\widehat d_t(x)^{\top},  \qquad 
  \Lambda_t^2:=\frac{\alpha_t^2}{\sigma_t^4}\,\gamma_t^+\gamma_t^-\,\|m_t^+-m^-_t\|^2
\end{equation}

By~\cref{prop:nonneg-eigs}, in this case $H_t(x)$ has at most one non-negative eigenvalue.
Indeed, from~\cref{eq:decoFisher}, $N=\widehat d_t$, and the only direction along which $H_t$ can lose negativity is therefore the
one selected by the classifier.

\section{Gaussian pairs}
\label{sec:Gaussianpair}
We start considering the relevant case of Gaussian pairs, which allows 
to pave the way for results with more general components. We let $p_0(x\mid\pm)=\varphi^\pm(x)=\mathcal{N}(x; \mu^\pm,\Sigma^\pm)$, so that  
$p_t(\cdot\mid\pm)=\mathcal{N}(\mu_t^\pm,C_t^\pm)$ with $\mu_t^\pm=\alpha_t\mu^\pm$ and
$C_t^\pm=\alpha_t^2\Sigma^\pm+\sigma_t^2\mathbb{I}$.
First, we state
a specialization of the result of~\cref{cor:hessianfisher}. We  have the following:
\begin{proposition}[Hessian decomposition for Gaussian pairs]\label{prop:gauss-pair}
For every $x\in\mathbb R^n$ and $t\in[0,T]$,
\begin{equation}
\label{eq:hess-gaussian}
 H_t(x)=-A_t(x)+\mathcal I_t(x), 
 \qquad A_t(x)=\gamma_t^+(x)\,(C_t^+)^{-1}+\gamma_t^-(x)\,(C_t^-)^{-1}\succ0
 \end{equation}
\end{proposition}
\begin{proof}
The claim follows directly from  \cref{lem:tweedie} and the Gaussian covariance definition.
\end{proof}

\subsection{Ridgeline reduction}
We introduce the notion of ridgeline from~\cite{LindsayRayTopography} -- the locus on which the critical points of $p_t$ lie -- specialized to our setting to reduce the study of the zeroes of the score, and in particular speciation points, to a one-dimensional problem.
For $\theta\in[0,1]$, define the weighted log-likelihood
\begin{equation}\label{eq:L-theta}
  L_{t,\theta}(x) := \theta\,\log p_t(x\mid +) + (1-\theta)\,\log p_t(x\mid -),
\end{equation}
i.e.\ the log-density, up to normalisation, of the geometric interpolation between the two classes.
By \cref{eq:score-decomp}, $x$ is a critical point of $p_t$ if and only if
$S_t(x)=\gamma_t^+(x)S_t^+(x)+(1-\gamma_t^+(x))S_t^-(x)=0$, that is, if and only if $x$ is a critical
point of $L_{t,\theta}$ for the value $\theta=\gamma_t^+(x)$. Critical points of $p_t$ therefore
correspond to the pairs $(x,\theta)\in\mathbb{R}^n\times(0,1)$ such that
\begin{equation}\label{eq:critical-pairs}
  \text{(i)}\ \ \nabla_x L_{t,\theta}(x)=0,
  \qquad
  \text{(ii)}\ \ \theta=\gamma_t^+(x).
\end{equation}
Condition (i) locates the critical points of the
interpolated density while condition (ii) is a self-consistency requirement.
For Gaussian components,  
the score is $S_t^\pm(x)=(C_t^\pm)^{-1}\big(\mu_t^\pm-x\big)$
and i) is a linear system with the unique solution 
\begin{equation}    
  x=\xi_t(\theta)=\bigl[\theta\,(C_t^+)^{-1}+(1-\theta)\,(C_t^-)^{-1}\bigr]^{-1}
                \bigl[\theta\,(C_t^+)^{-1}\mu_t^+ + (1-\theta)\,(C_t^-)^{-1}\mu_t^-\bigr]
\label{eq:gaussiansol}
\end{equation}
The curve $\theta\mapsto \xi_t(\theta)$, which joins the two centers ($\xi_t(0)=\mu_t^-,\xi_t(1)=\mu_t^+$), is the ridgeline of
Ray and Lindsay~\cite{LindsayRayTopography}. Condition ii) is then enforced finding the zeros of the reduced function:
\begin{equation}\label{eq:ridgeline-fixed-point}
  F_t(\theta):=\theta -\gamma_t^+\bigl(\xi_t(\theta)\bigr)
\end{equation}

It is convenient to work with 
the following form of the reduced function. Dropping the $t$-subscript, from $\ell=\log(\gamma^+/\gamma^-)$ and $\gamma^-=1-\gamma^+$:
\begin{equation}
\gamma^+=\frac{1}{1+e^{-\ell}}=\mathrm{sigmoid}(\ell_t)
\end{equation}
and solving for $\ell$ the equation $\theta=\frac{1}{1+e^{-\ell}}$ gives
 $\ell(\theta)=\log\frac{\theta}{1-\theta}=\operatorname{logit}\theta$.
Hence
\begin{equation}
\label{eq:logitzero}
\theta=\gamma_t^+(\xi_t(\theta))\iff\operatorname{logit}\theta=\ell_t(\xi_t(\theta))\iff F_t(\theta)=\operatorname{logit} \theta -\log\frac{\pi_+ \varphi^+(\xi_t(\theta))}{\pi_- \varphi^-(\xi_t(\theta))} =0
\end{equation}
and the two forms are equivalent since the sigmoid is a bijection between $\mathbb R$ and $(0,1)$.
When the covariances of the mixture are the same,  letting
$\Delta_t \mu:=\mu_t^+-\mu_t^-=e^{-t}(\mu^+-\mu^-)$ and $\delta_t^2:=\Delta_t\mu^\top C_t^{-1}
\Delta_t \mu$,
\begin{equation}
\ell_t(\xi_t(\theta))=\log\frac{\pi_+}{\pi_-}+\Big(\theta-\tfrac12\Big)\delta_t^2
\end{equation}
and substituting in the last of~\cref{eq:logitzero} we find the explicit form
\begin{equation}
F_t(\theta)=\operatorname{logit}\theta-\log \frac{\pi_+}{\pi_-}-\Big(\theta-\tfrac12\Big)\delta_t^2
\end{equation}
so that the critical points are the intersection of $\operatorname{logit}\theta$ and a straight line of slope $\delta_t^2$.

\begin{example}[Explicit computation of the ridgeline for a Gaussian pair]\label{ex:ridge-example}
We first consider a Gaussian pair with the 
same covariance $\Sigma=\Sigma^\pm$ and
$C_t=C_t^\pm$. Hence $A_t(\theta)=C_t^{-1}$ and
$b_t(\theta)=C_t^{-1}\bigl(\theta\mu_t^++(1-\theta)\mu_t^-\bigr)$. The ridgeline
is the segment:
\begin{equation}\label{eq:ridgeline-segment}
x=\xi_t(\theta)=A_t(\theta)^{-1}b_t(\theta) =\theta\mu_t^++(1-\theta)\mu_t^-=e^{-t}\,\xi_0(\theta),\qquad\theta\in[0,1],
\end{equation}
Setting
$\Delta_0\mu:=\mu^+-\mu^-$, the ridgeline is thus always  parallel to $\Delta_0\mu$, has length $e^{-t}\|\Delta_0 \mu\|$, and lies
at distance $e^{-t}\|P^\perp\mu^+\|$ from the origin, where $P^\perp$ is the orthogonal projection onto the normal to
$\Delta_0\mu$.
The ridgeline evolves in time by contracting self-similarly towards the
origin: each point moves radially according to $\partial_t\xi_t(\theta)=-\xi_t(\theta)$. 

\medskip

\noindent In \cref{fig:ridge_exa}, we show, for different diffusion times, the evolution of the ridgeline with  $\pi_+=0.7$, $\pi_-=0.3$, centers $\mu^+=(2,1)^\top$, $\mu^-=(-1.5,-0.5)^\top$, and common covariance
  {\small $\Sigma = \begin{pmatrix} 0.72 & 0.39 \\ 0.39 & 0.42 \end{pmatrix}.
$} 
\begin{figure}[ht]
  \centering
\includegraphics[width=0.85\textwidth]{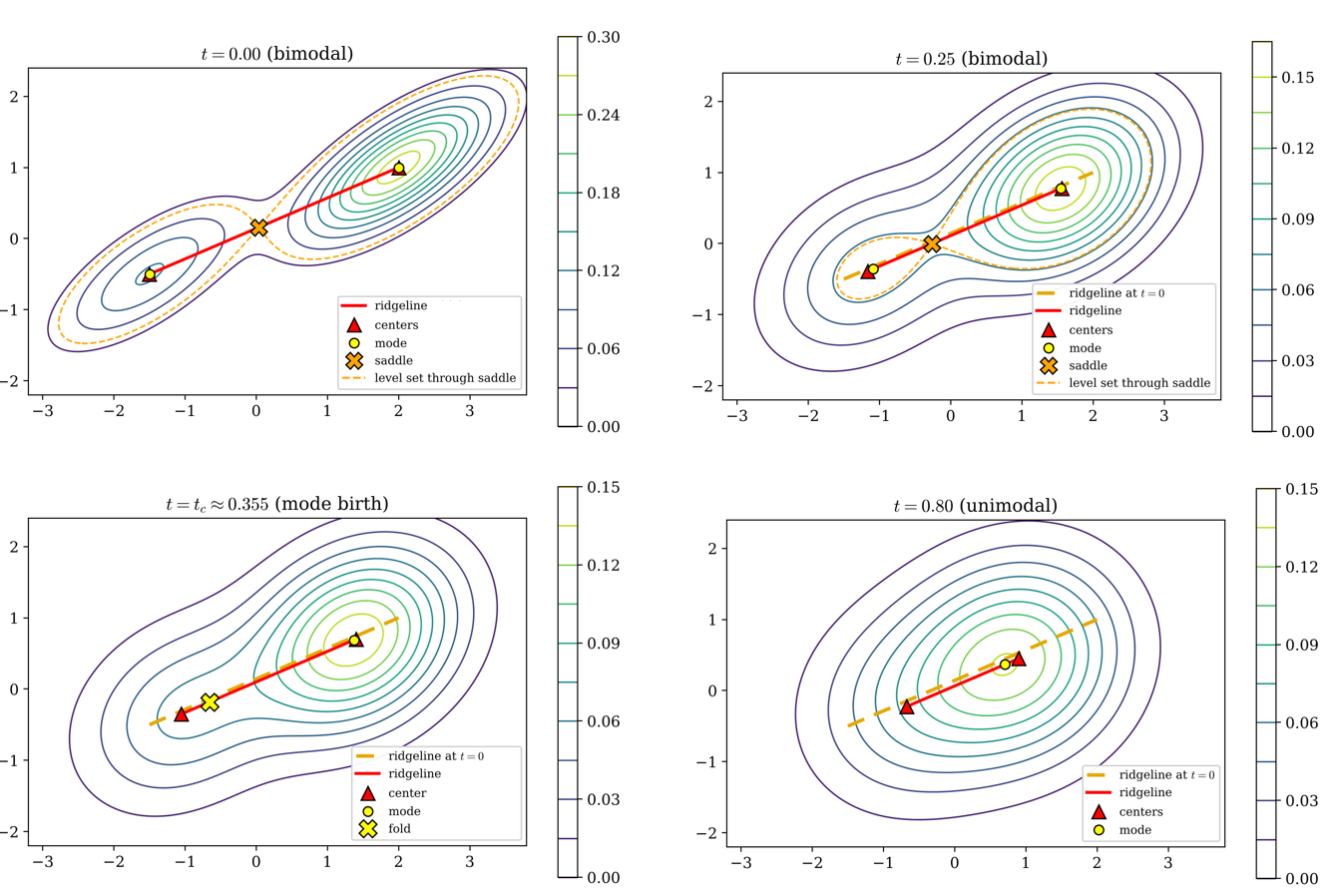}
  \caption{Example~\ref{ex:ridge-example} with equal covariances: density contourlines 
  and
  evolution of the ridgeline at different diffusion times, including
  speciation time. Circles mark modes, orange crosses saddles, and the yellow cross the fold point at $t=t_c$. 
  }
  \label{fig:ridge_exa}
\end{figure}
\medskip

\noindent 
For generic covariances, the ridgeline is not straight but curved.
To visualize this, we repeat the previous example with the same 
data but we take $\Sigma^+=\Sigma$ as above and 
  $\Sigma^- = {\small \begin{pmatrix} 0.45 & -0.25 \\ -0.25 & 0.70 \end{pmatrix}}$. 
  In this case we compute numerically
  the curve $\xi_t(\theta)$. 
As diffusion proceeds forward, the ridgeline straightens rapidly as both covariances approach the identity. The qualitative picture of the mode evolution is unchanged. The light mode and the saddle annihilate in a saddle-node bifurcation, now at $t_c\approx0.410$, while the heavy mode persists (see~\cref{fig:ridge_exb}). 

\begin{figure}[ht]
  \centering
\includegraphics[width=0.85\textwidth]{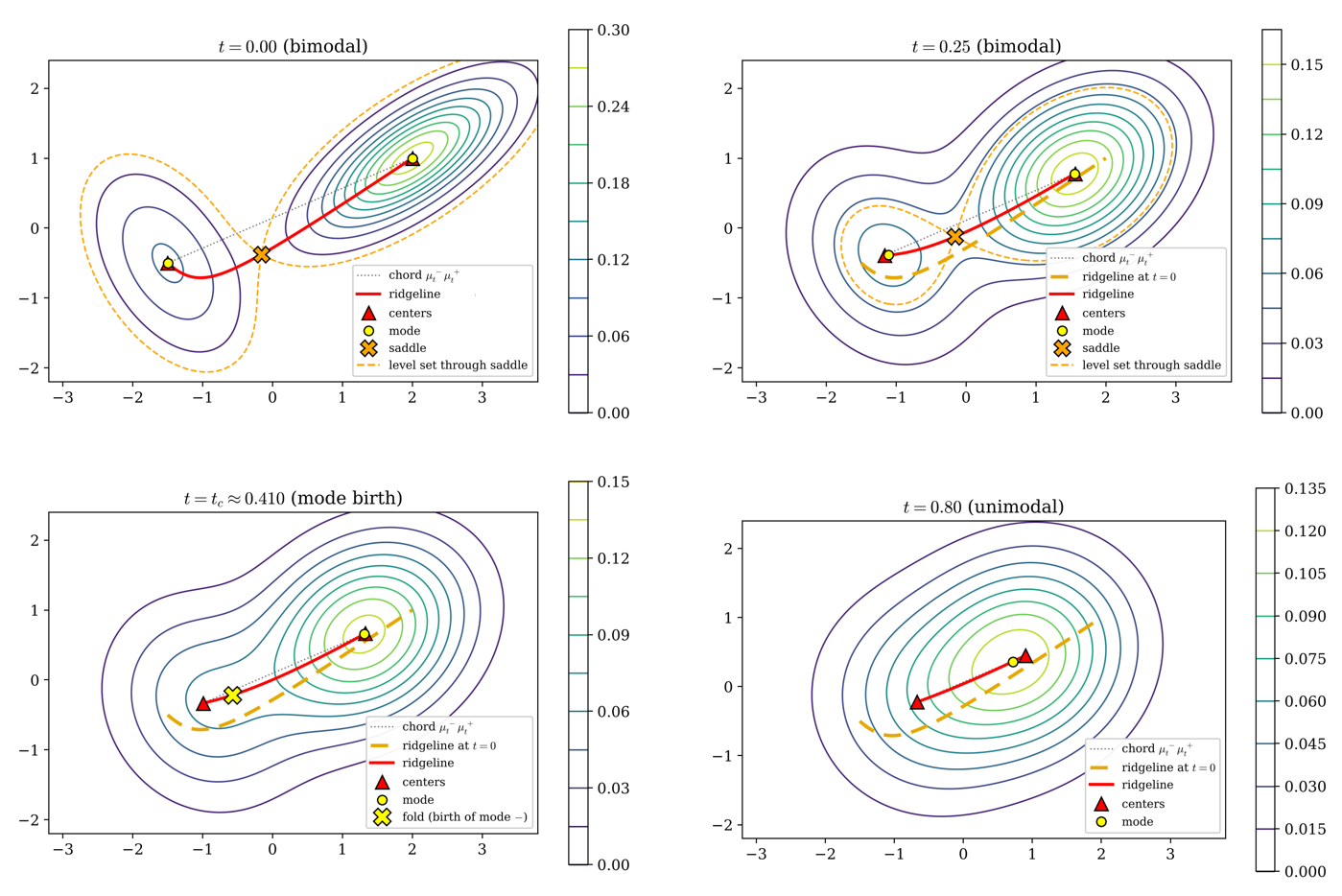}
  \caption{Example~\ref{ex:ridge-example} with different covariances: density contourlines 
  and
  evolution of the ridgeline at different diffusion times, including
  speciation time. Circles mark modes, orange crosses saddles, and the yellow cross the fold point at $t=t_c$.}
  \label{fig:ridge_exb}
\end{figure}
\end{example}

\begin{remark}[Stability of the self-consistency map]\label{rem:stability}
Consider the 
\cref{eq:logitzero} equation
which amounts to solving the fixed point problem
\begin{equation}\label{eq:ridgeline-fixed-point1}
\operatorname{logit}\theta=\log \frac{\pi_+}{\pi_-}-\Big(\theta-\tfrac12\Big)\delta_t^2
 \to 
\theta=G_t(\theta):=\operatorname{sigmoid}\left(
\log \frac{\pi_+}{\pi_-}-\Big(\theta-\tfrac12\Big)\delta_t^2\right)
 \end{equation}
The iteration
$\theta\mapsto G_t(\theta)$ alternates two steps: first it finds the critical point
$\xi_t(\gamma)$ of the weighted log-likelihood with frozen weights, and then
it recomputes the posterior weight at that point. Modes of $p_t$ are
the attracting fixed points, namely, 
a fixed point $\theta_*$ is an attractor if $|G_t'(\theta_*)|<1$
(repeller if $|G_t'(\theta_*)|>1$). Saddles are the repelling
fixed points. A degenerate critical point,
$G_t'(\theta_c)=1$, is where an attracting and a repelling fixed point merge and
disappear, a saddle--node bifurcation of $p_t$ (fold for non-equal weights,  pitchfork for equal weights).
\end{remark}

\subsection{Nature of the critical points}
We derive here the conditions that
underlie the nature of the critical points. Beforehand,
the next lemma makes the ridgeline reduction rigorous. 

\begin{lemma}\label{lem:bijection}
The map $\theta\mapsto\xi_t(\theta)$ is a bijection from the zeros of $F_t$ in $(0,1)$ onto the critical points of $p_t$, with inverse $x_*\mapsto\gamma_t^+(x_*)$. Moreover, $F_t$ has at least one zero in $(0,1)$.
\end{lemma}

\begin{proof}
By~\cref{eq:L-theta}, for every $\theta\in[0,1]$,
\begin{equation}\label{eq:gradL}
\nabla_xL_{t,\theta}(x)=\theta\,S_t^+(x)+(1-\theta)\,S_t^-(x),\qquad
\nabla_x^2L_{t,\theta}=-\big[\theta(C_t^+)^{-1}+(1-\theta)(C_t^-)^{-1}\big]\prec0 .
\end{equation}
Hence $L_{t,\theta}$ is strictly concave, and its unique critical point is $\xi_t(\theta)$. Comparing \eqref{eq:gradL} with $S_t=\gamma_t^+S_t^++\gamma_t^-S_t^-$ shows that
\begin{equation}\label{eq:S_equals_gradL}
\gamma_t^+(x)=\theta\quad\Longrightarrow\quad S_t(x)=\nabla_xL_{t,\theta}(x).
\end{equation}

\emph{Zeros give critical points.} Let $F_t(\theta_*)=0$ and set $x_*:=\xi_t(\theta_*)$. Then $\gamma_t^+(x_*)=\theta_*$, so by \eqref{eq:S_equals_gradL}, $S_t(x_*)=\nabla_xL_{t,\theta_*}(x_*)=0$.\\
\emph{Every critical point arises this way.} Let $S_t(x_*)=0$ and set $\theta_*:=\gamma_t^+(x_*)\in(0,1)$. By \eqref{eq:S_equals_gradL}, $\nabla_xL_{t,\theta_*}(x_*)=S_t(x_*)=0$. Since $\xi_t(\theta_*)$ is the unique critical point of $L_{t,\theta_*}$, we get $x_*=\xi_t(\theta_*)$, and therefore $F_t(\theta_*)=\theta_*-\gamma_t^+\big(\xi_t(\theta_*)\big)=0$.\\
\emph{Injectivity.} If $\xi_t(\theta_1)=\xi_t(\theta_2)=x_*$ with $F_t(\theta_1)=F_t(\theta_2)=0$, then $\theta_1=\gamma_t^+(x_*)=\theta_2$.
\end{proof}
We now characterize the nature of the critical points on the ridgeline and we show that the critical direction is tangent to the ridgeline.
\begin{proposition}\label{prop:critical_nature}
Let $t\in[0,T]$ be fixed and let $x_*=\xi_t(\theta_*)$ be a critical point, with $F_t(\theta_*)=0$. Then
\begin{equation}\label{eq:detH}
\det H_t(x_*)=(-1)^n\det A_t(x_*)\,F_t'(\theta_*).
\end{equation}
The nature of the critical point $x_*$ is determined by the sign of $F_t'(\theta_*)$:
\begin{enumerate}
\item[a)] if $F_t'(\theta_*)>0$, then $x_*$ is a nondegenerate local maximum of $p_t$ (a mode);
\item[b)] if $F_t'(\theta_*)=0$, then $\ker H_t(x_*)$ is one-dimensional and $x_*$ is a bifurcation point
\item[c)] the degenerate direction is tangent to the ridgeline.
\end{enumerate}
\end{proposition}

\begin{proof}
\textit{Determinant of the Hessian.} Set $\Delta S_t:=S_t^+-S_t^-$, so that by~\cref{eq:fisher-between} $\mathcal I_t=\gamma_t^+\gamma_t^-\,\Delta S_t\,\Delta S_t^{\top}$ and 
by~\cref{eq:grad-posterior} $\nabla\gamma_t^+=\gamma_t^+\gamma_t^-\,\Delta S_t$.
Since $F_t(\theta_*)=0$, we have $\gamma_t^+(x_*)=\theta_*$ and setting $A_*=A_t(x_*)=\theta_*(C_t^+)^{-1}+(1-\theta_*)(C_t^-)^{-1}$ and $\Delta S_*:=\Delta S_t(x_*)$, relation~\cref{eq:hess-gaussian} becomes
\begin{equation}\label{eq:H_crit}
H_t(x_*)=-A_*+\theta_*(1-\theta_*)\,\Delta S_*\,\Delta S_*^{\top}
\end{equation}
By the chain rule,
\begin{equation}
F_t'(\theta)=1-\nabla\gamma_t^+\big(\xi_t(\theta)\big)\cdot\xi_t'(\theta),
\end{equation}
and observing that, 
by~\cref{eq:gaussiansol}, $\xi_t'(\theta_*)=A_*^{-1}\Delta S_*$,
at $\theta=\theta_*$ we have
\begin{equation}\label{eq:Fprime_crit}
F_t'(\theta_*)=1-\theta_*(1-\theta_*)\,\Delta S_*^{\top}A_*^{-1}\Delta S_*
\end{equation} 
The matrix determinant lemma applied to \cref{eq:H_crit} gives by
\cref{eq:Fprime_crit}
\begin{equation}
\det H_t(x_*)=\det(-A_*)\det\big(1-\theta_*(1-\theta_*)\,\Delta S_*^{\top}A_*^{-1}\Delta S_*\big)
=(-1)^n\det A_*\,F_t'(\theta_*),
\end{equation}
where we used that $A_*\succ0$. This is \cref{eq:detH}. \\
\emph{Nature of $x_*$.} 
Idea: The matrix $H_t(x_*)=-A_*+c\,\Delta S_*\Delta S_*^\top$, with $c=\theta_*(1-\theta_*)>0$, is the sum of a negative definite matrix ($-A_*$) and a positive
perturbation of rank 1.
Such a perturbation can change the sign
of at maximum one eigenvalue, so  $H_t(x_*)$ has at least $n-1$ negative eigenvalues and we just have to check the sign of the last one. 
To do this, we
let $A_*^{1/2}$ be the symmetric square root of $A_*$, and we set $v=A_*^{-1/2}\Delta S_*$, so that
\begin{equation}
-H_t(x_*)=A_*^{1/2}\big(\mathbb{I}-c\,vv^{\top}\big)A_*^{1/2}.
\label{eq:H_factor}
\end{equation}
The spectrum of $M:=\mathbb I-c\,vv^{\top}$ is explicit. For $w\perp v$ we have $Mw=w$, so the eigenvalue $1$ has multiplicity $n-1$. Along $v$,
\begin{equation}
Mv=\big(1-c|v|^2\big)v, \qquad 
1-c|v|^2=1-\theta_*(1-\theta_*)\,\Delta S_*^{\top}A_*^{-1}\Delta S_*=F_t'(\theta_*)
\end{equation}
By \cref{eq:H_factor}, $H_t(x_*)=-{A_*^{1/2}}^{\top}MA_*^{1/2}$, so $H_t(x_*)$ is congruent to $-M$. Congruence preserves the number of positive, negative and zero eigenvalues. Hence $H_t(x_*)$ has $n-1$ negative eigenvalues and one eigenvalue with the sign of $-F_t'(\theta_*)$. 
Namely, if $F_t'(\theta_*)>0$, then all eigenvalues of $H_t(x_*)$ are negative and $x_*$ is a nondegenerate local maximum of $p_t$. If $F_t'(\theta_*)=0$, then $\ker M=\operatorname{span}\{v\}$, and $\dim\ker H_t(x_*)=1$. \\
\textit{Tangency.}
Since $P$ is invertible, $H_t(x_*)w=0$ if and only if $M(A_*^{1/2}w)=0$. Therefore
\begin{equation}
\ker H_t(x_*)=\operatorname{span}\{A_*^{-1/2}v\}=\operatorname{span}\{A_*^{-1}\Delta S_*\}=\operatorname{span}\{\xi_t'(\theta_*)\},
\end{equation}
so the degenerate direction is tangent to the ridgeline.
\end{proof}

\begin{corollary}[Degeneracy condition]
\label{cor:degenerate}
A critical point $x_*$ of $p_t$ is degenerate if and only if
\begin{equation}\label{eq:omega}
 \omega_t(x_*):=\gamma_t^+\gamma_t^-\,g_t^{\top}A_t^{-1}g_t=1 .
\end{equation}
\end{corollary}

\begin{proof}
Set $u:=A_t^{-1}g_t$ and $w:=\gamma_t^+\gamma_t^-\,g_t$, so that $A_t^{-1}\mathcal I_t=u\,w^{\top}$ has rank one. Then
\begin{equation}\label{eq:tracecirc}
\omega_t=w^{\top}u=\operatorname{tr}\big(u\,w^{\top}\big)=\operatorname{tr}\big(A_t^{-1}\mathcal I_t\big).
\end{equation}
Moreover $(u\,w^{\top})u=\omega_t\,u$, while $(u\,w^{\top})z=0$ for every $z\perp w$. Hence the eigenvalues of $A_t^{-1}\mathcal I_t$ are $\omega_t$, which is simple, and $0$, with multiplicity $n-1$. Writing~\cref{eq:hess-gaussian} as $H_t=-A_t\big(\mathbb I-A_t^{-1}\mathcal I_t\big)$, we obtain
\begin{equation}
\det H_t(x_*)=(-1)^n\det A_t(x_*)\,\big(1-\omega_t(x_*)\big),
\end{equation}
which vanishes if and only if $\omega_t(x_*)=1$. 
\end{proof}

\begin{remark}
$\omega_t$ is the classifier Fisher information measured in the metric $A_t^{-1}$. Speciation occurs when it reaches one, and $x_*$ is a mode when $\omega_t(x_*)<1$. Condition~\cref{eq:omega} allows to inspect the degeneracy without having to compute $F'_t$ and its zeros.
\end{remark}

\section{More general two-component distributions}
\label{sec:general}
Following the guideline traced by the work on the Gaussian pair in \Cref{sec:Gaussianpair}, we discuss here more 
general two-component distributions.

The analysis of the Gaussian pair in rests on a structural fact that does not depend on Gaussianity: the Hessian of the log-density of a two-component mixture splits into the posterior average of the component Hessians plus a rank-one term, and speciation is therefore governed by the competition between a curvature term and a rank-one destabilizing term along the separation direction, as in~\Cref{sec:Gaussianpair}. What was specific to the Gaussian case was that the curvature term was known in closed form. 
In this section we keep the rank-one structure and drop the explicit form of the components. We only require the averaged curvature to remain negative definite in the sense discussed above, i.e.  
\begin{equation}\label{eq:Wt}
  W_t(x):=-\sum_{\kappa=\pm}\gamma_t^\kappa(x)\,H_t^\kappa(x)
  =\frac{1}{\sigma_t^2}\mathbb I-\frac{\alpha_t^2}{\sigma_t^4}\Sigma_t^\kappa(x)\succ0 ,
\end{equation}
so that, by~\cref{eq:decoFisher},
$H_t=-W_t+\Lambda_t^2\,\hat d_t\hat d_t^{\top}$ is a rank-one perturbation of a negative
definite matrix. 
Under this assumption the results of~\Cref{sec:Gaussianpair} carry over with $W_t(x)$ in place of~$A_t$ 
\begin{proposition}
\label{prop:logprop}
Assume both components of the mixture are strictly log-concave. Then the ridgeline 
\begin{equation}
x_*=\xi_t(\theta) \ | \ \theta\,s_t^+(x) + (1-\theta)\,s_t^-(x) = 0,\ \theta\in[0,1]
\end{equation}
is a smooth curve containing all critical points of $p_t$, which correspond to the zeros of $F_t(\theta)=\gamma_t^+(\xi_t(\theta)) - \theta$.
\end{proposition}
In addition, the speciation criterion~\cref{cor:degenerate} reads
 as follows.
\begin{proposition}\label{prop:soft-dir}
Let $\delta m_t(x)=m_t^+-m_t^-$ and let
\begin{equation}\label{eq:omega}  \omega_t(x):=\Lambda_t^2\,\hat d_t^{\top}W_t^{-1}\hat d_t
  =\frac{\alpha_t^2}{\sigma_t^4}\,\gamma_t^+\gamma_t^-\,\delta m_t^{\top}W_t^{-1}\delta m_t
\end{equation}
Let $\mu_1\ge\mu_2\ge\dots\ge\mu_n$ be the eigenvalues of $H_t(x)$. Then
$\mu_2<0$ and $\operatorname{sign}\mu_1=\operatorname{sign}(\omega_t-1)$. In particular
$H_t\prec0$ if $\omega_t<1$; if $\omega_t=1$ the Hessian is degenerate and
\begin{equation}\label{eq:kerHt}
  \ker H_t=\operatorname{span}\{\hat u_t\},\qquad
  \hat u_t:=\frac{W_t^{-1}\hat d_t}{\|W_t^{-1}\hat d_t\|}.
\end{equation}
\end{proposition}

\begin{proof}
Since $\Lambda_t^2\hat d_t\hat d_t^{\top}\succeq0$ has rank one, Weyl's interlacing~\cite{HornJohnson2013} gives
$\mu_2(H_t)\le\mu_1(-W_t)<0$. By the matrix determinant lemma,
\begin{equation}
\det H_t = \det(-W_t)\,\big(1 - \Lambda_t^2\,\hat d_t^\top W_t^{-1}\hat d_t\big) = \det(-W_t)\,(1-\omega_t)\end{equation}
and
\begin{equation}
\operatorname{sign}\mu_1 = \frac{\operatorname{sign}\det H_t}{\operatorname{sign}(\mu_2\cdots\mu_n)} = \frac{(-1)^n\,\operatorname{sign}(1-\omega_t)}{(-1)^{n-1}} = \operatorname{sign}(\omega_t - 1)
\end{equation}
Finally, $H_tv=0$ iff $W_tv=\lambda_t(\hat d_t^{\top}v)\,\hat d_t$, i.e.\ $v\parallel W_t^{-1}\hat d_t$.
\end{proof}

\subsection{Fisher--soft mode misalignment}
From the above discussion, at a speciation point $(x_d,t_d)$, we recognize two distinguished directions: the first is the classifier boundary direction $\hat d_{t_d}(x_d)$ while the second is the kernel direction $\hat u_{t_d}(x_d)$ characterized by~\cref{prop:soft-dir}, which is the soft mode of the Hessian. Since $\hat u_{t_d} \propto W_{t_d}^{-1}\hat d_{t_d}$, the two directions coincide only when $\hat d_{t_d}$ is an eigenvector of $W_{t_d}$; in general, the anisotropy of $W_{t_d}$ tilts the soft mode away from $\hat d_{t_d}$. We quantify this tilt through the Fisher–soft mode misalignment angle $\Delta_{FS}$, defined by
\begin{equation}
 \cos\Delta_{FS}:=\ip{\hat{u}_{t_d}(x_d)}{\hat{d}_{t_d}(x_d)}=\frac{(\hat{d}_{t_d}(x_d))^\top (W_{t_d}(x_d))^{-1}\hat{d}_{t_d}(x_d)}{\| (W_{t_d}(x_d))^{-1}\hat{d}_{t_d}(x_d) \|},    
\end{equation}
which satisfies the following bound:
\begin{proposition}[Kantorovich lower bound]\label{prop:kantorovich}
Let $\mathcal K:=\lambda_{\max}(W_{t_d}(x_d))/\lambda_{\min}(W_{t_d}(x_d))$ be the condition number of $W_{t_d}(x_d)$. Then
\begin{equation}
\cos\Delta_{FS}\ \ge\ \frac{2\sqrt\mathcal K}{1+\mathcal K}  
\end{equation}
\end{proposition}
\begin{proof}
Set $ Z:=(W_{t_d}(x_d))^{-1}$ with spectrum in $[a,b]$, with $a=\lambda_{\min}(Z)$ and $b=\lambda_{\max}(Z)$, so that $\mathcal K=b/a$, where $a>0$ by $W_t\succ0 $. Set $w:=Z^{1/2}\hat{d}_{t_d}(x_d)$. Then $(\hat{d}_{t_d}(x_d))^{-1} Z \hat{d}_{t_d}(x_d)=\|w\|^2$, $\|\hat{d}_{t_d}(x_d)\|^2=w^\top Z^{-1}w$, $\|Z \hat{d}_{t_d}(x_d)\|^2=w^\top Z w$ and we can write 
\begin{equation}
\cos^2\Delta_{FS}=\frac{|w|^4}{(w^\top Zw)(w^\top Z^{-1}w)}\ \ge\ \frac{4ab}{(a+b)^2}
\end{equation}
by the Kantorovich inequality $(w^\top Z w)(w^\top Z^{-1}w)\le\frac{(a+b)^2}{4ab}|w|^4$ (see e.g.~\cite{zbMATH06125590}). Collecting $a^2$ at the denominator and simplifying the resulting expression yields the first bound observing
that since $\hat d^\top Z\hat d>0$, the angle is in $[0,\pi/2)$. 
\end{proof}
\begin{remark}[Low intrinsic dimension and conditioning of $W_t$]\label{rem:lowdim}
None of the results above requires the data to concentrate near a low-dimensional set.
However, such structure, which is commonly known as manifolds hypothesis (see, e.g.~\cite{fefferman2016testing}), plays a role 
in~\cref{prop:kantorovich} through the condition number of $W_t$. To fix ideas,
let $\mathrm{SNR}_t:= \alpha_t^2/\sigma_t^2$ and consider Gaussian components with covariance 
$C_t^\pm = \alpha_t^2 \Sigma^\pm + \sigma_t^2 I$. Every eigenvalue of $(C_t^\pm)^{-1}$
lies in $\big[(\alpha_t^2 \lambda_{\max}(\Sigma^\pm) + \sigma_t^2)^{-1},\, \sigma_t^{-2}\big]$,
and $W_t(=A_t) = \gamma_t^+ (C_t^+)^{-1} + \gamma_t^- (C_t^-)^{-1}$ is a convex combination of
the two, hence at time $t$
the condition number is such that 
\begin{equation}\label{eq:kappa_snr}
\mathcal K \le 1 + \mathrm{SNR}_t \max_{\pm} \lambda_{\max}(\Sigma^\pm).
\end{equation}
If the two components share the covariance $\Sigma$, then $A_t = (C_t)^{-1}$ and
\begin{equation}
\mathcal K = \frac{1 + \mathrm{SNR}_t\, \lambda_1(\Sigma)}{1 + \mathrm{SNR}_t\, \lambda_d(\Sigma)} .
\end{equation}
When $\Sigma$ is approximately low-rank, i.e.\ a few large eigenvalues followed by a tail
with small sum as in \cite[Assumption~2]{iguchi2026diffusion}, one has
$\lambda_d(\Sigma) \approx 0$ and the bound \eqref{eq:kappa_snr} is essentially attained:
the directions orthogonal to the data subspace all carry curvature close to $\sigma_t^{-2}$,
whereas the few data directions carry curvature close to $(\alpha_t^2 \lambda_i(\Sigma) + \sigma_t^2)^{-1}$.
The resulting anisotropy of $A_t$ grows with $\mathrm{SNR}_t$ and with the variance along the
data subspace, so that the misalignment angle $\Delta$ between the guidance direction
$\hat d_t$ and the split direction $\hat u_t \propto A_t^{-1} \hat d_t$ can be large.
Low intrinsic dimension is therefore precisely the regime in which the preconditioned
direction $A_t^{-1} g$ is expected to differ most from the raw guidance $g$, with a gain
up to $(1+\mathcal K_t)/(2\sqrt{\mathcal K_t})$.
\end{remark}

\section{Analysis of score perturbation and score leverage}
\label{sec:pertur}
Equipped with the previous results, we study now how a perturbation of the score moves the time and the position of a density speciation event. We consider the perturbed drift
$\widetilde S_t=S_t+\delta S_t$, 
where $\delta S_t$ is a smooth vector field. To carry out this program, we use again the concept of ridgeline. 

\subsection{Reduction to a scalar equation on the ridgeline}

\begin{proposition}[Perturbed ridgeline]\label{prop:pertrid}
Let $x_*=\xi_t(\theta)$ denote the unperturbed ridgeline,
$\varepsilon_t := \sup_{\theta\in[0,1]}|\delta S_t(\xi_t(\theta))|$, and
assume $H_t^\kappa\preceq -m_t\mathbb I$ ($\kappa=\pm$) and
$\|\nabla_x\delta S_t\|\le L_t<m_t$ on the tube $\mathcal T_{r_t}$,
$r_t:=\varepsilon_t/(m_t-L_t)$. Then:
\begin{enumerate}
\item[(i)] for every $\theta\in[0,1]$, \eqref{eq:pertrid} has a unique
solution $\tilde x_*(\theta)$ in $\bar B_{r_t}(x_*(\theta))$, and
$\theta\mapsto\tilde x_*(\theta)$ is $C^k$;
\item[(ii)] the zeros of $S_t+\delta S_t$ in $\mathcal T_{r_t}$ are exactly
the points $\tilde x_*(\gamma)$ with $G_t(\gamma)=0$, $\gamma\in(0,1)$;
\item[(iii)] $|\tilde x_*(\theta)-x_*(\theta)|
\le |\delta S_t(x_*(\theta))|/(m_t-L_t)$ for all $\theta\in[0,1]$.
\end{enumerate}
\end{proposition}

\begin{proposition}[Perturbed ridgeline]\label{prop:pertrid}
Let $\delta S_t\in C^k(\mathbb R^n;\mathbb R^n)$, $k\ge 1$, and assume that
$H_t^\kappa(x)\preceq -m_t\,\mathbb I$ for all $x\in\mathbb R^n$, and $\|\nabla_x\delta S_t(x)\|\le L_t$ for all $x$, with $0\le L_t<m_t$. Then:
\begin{enumerate}
\item[(i)] for every $\theta\in[0,1]$ the equation
\begin{equation}\label{eq:pertrid}
\widetilde L_{t,\theta}(x) := (1-\theta)\,S_t^-(x) + \theta\,S_t^+(x) + \delta S_t(x) = 0
\end{equation}
has a unique solution $\tilde x_*(\theta)$, and $\theta\mapsto\tilde x_*(\theta)$
is of class $C^k$. We call this curve the perturbed ridgeline
\item[(ii)] $x$ is a zero of $S_t+\delta S_t$ if and only if
$x=\tilde x_*(\gamma)$ for some $\gamma\in(0,1)$ such that
\begin{equation}\label{eq:pertG}
G_t(\gamma) := \ell_t\big(\tilde x_*(\gamma)\big) - \log\frac{\gamma}{1-\gamma} = 0,
\end{equation}
and in that case $\gamma=\gamma_t^+(x)$. Moreover $G_t$ has at least one zero
in $(0,1)$, so $S_t+\delta S_t$ has at least one zero.
\end{enumerate}
\end{proposition}

\begin{proof}
(i) The Jacobian $J_\theta=(1-\theta)H_t^-+\theta H_t^++\nabla_x\delta S_t$ satisfies
$v^\top J_\theta v\le -(m_t-L_t)\|v\|^2$, since the convex combination of the
$H_t^\kappa$ is $\preceq -m_t\mathbb I$ and
$v^\top\nabla_x\delta S_t\,v\le L_t\|v\|^2$. Hence $-\widetilde L_{t,\theta}$ is
continuous and strongly monotone with constant $m_t-L_t$: it has a zero by the
Browder--Minty theorem, and the zero is unique by strong monotonicity.
Moreover $J_\theta$ is invertible, and since $\widetilde L_{t,\theta}$ is
$C^k$ in $(x,\theta)$, the implicit function theorem gives
$\tilde x_*\in C^k$.

(ii) If $S_t(x)+\delta S_t(x)=0$, then, since
$S_t=\gamma_t^+S_t^++\gamma_t^-S_t^-$, the point $x$ solves
\eqref{eq:pertrid} with $\theta=\gamma_t^+(x)\in(0,1)$; by uniqueness
$x=\tilde x_*(\gamma_t^+(x))$, and $\ell_t(x)=\log\frac{\gamma}{1-\gamma}$
because $\gamma_t^+=(1+e^{-\ell_t})^{-1}$. Conversely, \eqref{eq:pertG}
gives $\gamma_t^+(\tilde x_*(\gamma))=\gamma$, so \eqref{eq:pertrid} at
$x=\tilde x_*(\gamma)$ reads $S_t+\delta S_t=0$. Finally,
$\gamma\mapsto\ell_t(\tilde x_*(\gamma))$ is continuous on $[0,1]$, hence
bounded, so $G_t(0^+)=+\infty$ and $G_t(1^-)=-\infty$.
\end{proof}

\begin{proposition}[Perturbed ridgeline]\label{prop:pertrid}
Assume that $H_t^\kappa(x)\preceq-m\mathbb I$ for all $x\in\mathbb R^n$ and $\kappa\in\{-,+\}$,
with $m>0$, and that $\delta S_t$ is $L$-Lipschitz with $0\le L<m$. Then:
\begin{enumerate}[label=(\roman*)]
\item for every $\theta\in[0,1]$ the equation
\begin{equation}\label{eq:pertrid}
 \widetilde L_{t,\theta}(x):= (1-\theta)\,S_t^-(x)+\theta\,S_t^+(x)+\delta S_t(x)=0
\end{equation}
has a unique solution $\widetilde x_*(\theta;\delta S)$, and $\theta\mapsto \widetilde x_*(\theta;\delta S)$ is smooth.
We call this curve the perturbed ridgeline
\item $x$ is a zero of $S_t+\delta S_t$ if and only if $x=\widetilde x_*(\gamma;\delta S)$ for some
$\gamma\in(0,1)$ with
\begin{equation}\label{eq:pertG}
  G_{\delta,t}(\gamma;\delta S):=\ell_t\big(x_t^*(\gamma;\delta S)\big)-\log\frac{\gamma}{1-\gamma}=0 ,
\end{equation}
and in that case $\theta=\gamma_t^+(x)$.
\end{enumerate}
\end{proposition}

\begin{proof}
(i) The Jacobian of~\cref{eq:pertrid}, 
$(1-\theta)H_t^-+\theta H_t^+ +\nabla_x\delta S_t$, has symmetric part
$\preceq-(m-L)\mathbb I$, so $-F_\gamma$ is strongly monotone and has a unique zero
(Browder--Minty). Since $\nabla F_\gamma$ is invertible, smoothness in $\gamma$ follows
from the implicit function theorem.
(ii) If $S_t(x)+\delta S_t(x)=0$, then $x$ solves \eqref{eq:pertrid} with $\gamma=\gamma_t^+(x)\in(0,1)$,
so $x=x_t^*(\gamma;\delta S)$ by uniqueness, and $\ell_t(x)=\log\frac{\gamma}{1-\gamma}$.
Conversely, \eqref{eq:pertG} gives $\gamma_t^+(x_t^*)=\gamma$, so \eqref{eq:pertrid} at
$x=x_t^*$ is exactly $S_t+\delta S_t=0$.
\end{proof}

\begin{remark}
The perturbation enters $G_{\delta,t}$ only through the displacement of the ridgeline. 
\end{remark}

\begin{lemma}[Degenerate zeros are double roots]\label{lem:degenerate_zeros}
Let $W_{\delta,t}(x,\gamma):=-(1-\gamma)H_t^-(x)-\gamma H_t^+(x)-\nabla\delta S_t(x)$ and
$g_t=S_t^+-S_t^-$. Along the perturbed ridgeline,
\begin{equation}\label{eq:doubleroot1}
  \partial_\gamma G_{\delta,t}(\gamma;\delta S)=\frac{1}{\gamma(1-\gamma)}-g_t^{\top}W_{\delta,t}^{-1}g_t ,
\end{equation}
evaluated at $x=x_t^*(\gamma;\delta S)$. At a zero $x=x_t^*(\gamma;\delta S)$ of $S_t+\delta S_t$,
\begin{equation}\label{eq:doubleroot2}
  \det\nabla(S_t+\delta S_t)(x)=\gamma(1-\gamma)\,\det(-W_{\delta,t}\,\partial_\gamma G_{\delta,t}(\gamma;\delta S)).
\end{equation}
Hence a zero is degenerate if and only if $\gamma$ is a multiple root of $G_{\delta,t}(\cdot;\delta S)$,
i.e.\ $G_{\delta,t}=\partial_\gamma G_{\delta,t}=0$; it is a fold if moreover $\partial_\gamma^2G_{\delta,t}\neq0$.
\end{lemma}

\begin{proof}
Let $\Phi(x,\gamma)$ be the left-hand side of \eqref{eq:doubleroot1}, so that
$\nabla_x\Phi=-W_{\delta,t}$, which is invertible under the assumptions of
Proposition~\ref{prop:pertrid}. Differentiating $\Phi(x_t^*(\gamma),\gamma)=0$ gives
$\partial_\gamma x_t^*=W_{\delta,t}^{-1}g_t$. Since $\nabla\ell_t=g_t$, this yields
\eqref{eq:doubleroot1}. Next, $S_t+\delta S_t=\Phi(x,\gamma_t^+(x))$ and, by
$\nabla\gamma_t^+=\gamma_t^+\gamma_t^-g_t$, 
$\nabla(S_t+\delta S_t)=-W_{\delta,t}+\gamma_t^+\gamma_t^-\,g_tg_t^{\top}$.
At a zero, $\gamma_t^+=\gamma$, and the matrix determinant lemma gives
$\det\nabla(S_t+\delta S_t)=\det(-W_{\delta,t})\big(1-\gamma(1-\gamma)\,g_t^{\top}W_{\delta,t}^{-1}g_t\big)$,
which is \eqref{eq:doubleroot2} by \eqref{eq:doubleroot1}.

\end{proof}

\begin{remark}\label{rem:sign}
Since the symmetric part of $W_{\delta,t}$ is positive definite, $\det W_{\delta,t}>0$, and
\cref{lem:degenerate_zeros} shows that the sign of $\partial_\gamma G_{\delta,t}$ determines the index of a
nondegenerate zero $x\in\mathbb R^n$, namely $\operatorname{sign}\det\nabla(S_t+\delta S_t)
=(-1)^n\operatorname{sign}\partial_\gamma G_{\delta,t}$. For $\delta S=0$ (and by continuity
for small $\delta S$), $\partial_\gamma G_{\delta,t}>0$ at a mode and $\partial_\gamma G_{\delta,t}<0$
at a saddle with one unstable direction. Consecutive simple roots of $G_{\delta,t}$ thus
alternate between modes and saddles along the ridgeline.
\end{remark}

\subsection{Shift of the fold for gradient--perturbations}

We consider the effect of gradient perturbations of the exact score. This scenario is encountered, for example, considering a classifier guidance term $\nabla \log \gamma^\kappa_t$ or a constant-direction steering of the form during the generative process. This family is such that
\begin{equation}
\nabla_x \Phi = S_t + \varepsilon \nabla_x \varphi_t
\end{equation}
where $\delta S_t =  \varepsilon \nabla_x \phi_t$.
We assume $\nabla\varphi_t$ Lipschitz, so that~\cref{prop:pertrid} applies for $|\varepsilon|$ small, and we assume that the unperturbed
bifurcation is a fold, i.e. we study how small perturbations affect the modal speciation of non-symmetric centers.

\medskip

\noindent We let $G_t^\varepsilon(\gamma):=G_{\delta,t}(\gamma)$ with $\delta S=\varepsilon\nabla\varphi_t$,
$W_t:=W_{0,t}$, and denote by
\begin{equation}\label{eq:5.6}
  \tau_t(\gamma):=\partial_\gamma x_t^*(\gamma;0)=W_t^{-1}g_t,\qquad
  \psi_t(\gamma):=\varphi_t\big(x_t^*(\gamma;0)\big)
\end{equation}
the ridgeline tangent and the restriction of the potential to the ridgeline.

\begin{lemma}\label{lem:5.5}
$\partial_\varepsilon G_t^\varepsilon(\gamma)\big|_{\varepsilon=0}=-\psi_t'(\gamma)$.
\end{lemma}

\begin{proof}
Differentiating~\cref{eq:pertrid} in $\varepsilon$ gives
$\partial_\varepsilon x_t^*|_{\varepsilon=0}=W_t^{-1}\nabla\varphi_t$. Since $\nabla\ell_t=g_t$ and
$W_t$ is symmetric,
$\partial_\varepsilon G_t^\varepsilon|_{\varepsilon=0}=-g_t^{\top}W_t^{-1}\nabla\varphi_t
=-\nabla\varphi_t\cdot\tau_t=-\psi_t'$.
\end{proof}

\begin{proposition}
[Fold displacement]\label{cor:foldshift}
Let $(\gamma_f,t_f)$ be a fold of $G^0$, i.e.\ $G^0=\partial_\gamma G^0=0$, with
$\partial_\gamma^2G^0\neq0$ and $\partial_tG^0\neq0$ there, and let $x_f=x_{t_f}^*(\gamma_f)$.
Then for $|\varepsilon|$ small there is a unique fold $(\gamma_f(\varepsilon),t_f(\varepsilon))$
near $(\gamma_f,t_f)$, smooth in $\varepsilon$, with
\begin{align}
  t_f(\varepsilon)-t_f&=\varepsilon\,\frac{\psi_{t_f}'(\gamma_f)}{\partial_tG^0}+O(\varepsilon^2),
  \label{eq:time-shift}\\
  \gamma_f(\varepsilon)-\gamma_f&=-\,\frac{\partial_\gamma\partial_tG^0\,\delta t_f
  -\varepsilon\,\psi_{t_f}''(\gamma_f)}{\partial_\gamma^2G^0}+O(\varepsilon^2),
  \label{eq:gamma-shift}\\
  x_f(\varepsilon)-x_f&=\tau_{t_f}(\gamma_f)\,\delta\gamma_f+\partial_tx^*\,\delta t_f
  +\varepsilon\,W_{t_f}^{-1}\nabla\varphi_{t_f}(x_f)+O(\varepsilon^2),
  \label{eq:space-shift}
\end{align}
where $\delta t_f,\delta\gamma_f$ are the first-order terms in \eqref{eq:time-shift}--\eqref{eq:gamma-shift}
and all derivatives of $G^0$ and $x^*$ are evaluated at $(\gamma_f,t_f)$. Moreover,
\begin{equation}\label{eq:5.10}
\psi_{t_f}'(\gamma_f)=\|W_{t_f}^{-1}g_{t_f}\|\;\langle \hat u_{t_f}(x_f),\nabla\varphi_{t_f}(x_f) \rangle,
\end{equation}
so to first order the fold time is moved only by the component of $\nabla\varphi$ along the
split direction~$\hat u$.
\end{proposition}

\begin{proof}
The fold equations $G^\varepsilon=\partial_\gamma G^\varepsilon=0$ have Jacobian with respect
to $(\gamma,t)$
\begin{equation}
  \begin{pmatrix}\partial_\gamma G^0&\partial_tG^0\\ \partial_\gamma^2G^0&\partial_\gamma\partial_tG^0\end{pmatrix}
  =\begin{pmatrix}0&\partial_tG^0\\ \partial_\gamma^2G^0&\partial_\gamma\partial_tG^0\end{pmatrix},
\end{equation}
with determinant $-\partial_tG^0\,\partial_\gamma^2G^0\neq0$, and the implicit function theorem
gives a smooth branch. By Lemma~\ref{lem:5.5}, linearising the two equations gives
$\partial_tG^0\,\delta t_f-\varepsilon\psi'=0$ and
$\partial_\gamma^2G^0\,\delta\gamma_f+\partial_\gamma\partial_tG^0\,\delta t_f-\varepsilon\psi''=0$,
i.e.\ \eqref{eq:time-shift}--\eqref{eq:gamma-shift}. Differentiating
$x_f(\varepsilon)=x_{t_f(\varepsilon)}^*(\gamma_f(\varepsilon);\varepsilon)$ gives \eqref{eq:space-shift}.
Finally, at the fold $\partial_\gamma G^0=0$ means $\delta_{t_f}(x_f)=1$, so by~\cref{prop:soft-dir} $\tau_{t_f}(\gamma_f)=W_{t_f}^{-1}g$ is parallel to $\hat u_{t_f}(x_f)$,
which gives \eqref{eq:5.10}.
\end{proof}
\begin{remark}[Relation with the Lyapunov--Schmidt reduction of work~\cite{CausinMarta2026}]\label[remark]{rem:LS}
In the present work we have mainly dealt with the tool of the ridgeline: its
advantage is that the reduction is global and the
reduced variable has a direct probabilistic meaning.
However, explicitly constructing the ridgeline in 
a non trivial case is not
an easy task. In general,
one can perform a local Lyapunov-Schmidt reduction~\cite{GolubitskyI}, yielding  ridgeline-blind fold time and space shifts, which are
correspondent to the present ones. 
Indeed, we can show that
the two approaches yield the same results. For brevity, we focus  on the time shift formula. Differentiating $G_t$ at fixed $\gamma$ and $S_t$ at fixed $x$ gives
$\partial_tG=-\partial_t\ell_t-\langle\tau_t,\partial_t\Phi_t\rangle$, with $\tau_t = W_t^{-1}g_t$, and
$\langle\tau_t,\partial_tS_t\rangle=\langle\tau_t,\partial_t\Phi_t\rangle
+\omega_t\,\partial_t\ell_t$, since $\partial_t\gamma_t^+=\gamma_t^+\gamma_t^-\partial_t\ell_t$
and $\gamma_t^+\gamma_t^-\langle\tau_t,g_t\rangle=\omega_t$. At the fold
$\omega_{t_f}(x_f)=1$, hence
$\partial_tG^0=-\langle\tau_{t_f},\partial_tS_{t_f}\rangle
=-\|\tau_{t_f}\|\,\langle\hat u,\partial_tS_{t_f}\rangle$
and \eqref{eq:time-shift} becomes the Lyapunov--Schmidt formula (cf. 
the corresponding result in~\cite{CausinMarta2026})
\begin{equation}\label{eq:ls-time-shift}
t_f(\varepsilon)-t_f=-\varepsilon\,
\frac{\langle\hat u,\nabla\varphi_{t_f}(x_f)\rangle}{\langle\hat u,\partial_tS_{t_f}(x_f)\rangle}+O(\varepsilon^2)
\end{equation}
A similar argument can be used for the space shift formula. For ease of computation, the numerical experiments carried out in~\Cref{sec:experiments} 
are performed according to
the viewpoint of the Lyapunov-Schmidt reduction. 
\end{remark}

\begin{remark}[Read-out along the ridgeline]\label{rem:readout}
By~\cref{cor:foldshift}, the speciation time responds at first order only to the component of the perturbation along the ridgeline tangent $\tau$, which is the critical direction of the fold. A perturbation normal to $\tau$ shifts $t_f$ only at order $\varepsilon^2$, but it still displaces the fold at order $\varepsilon$ through the term $\varepsilon W^{-1}\nabla\varphi$ in, which moves the ridgeline itself. The position shift thus splits into a slide along the soft direction and one transversal to it. 
\end{remark}

\begin{example}[Constant perturbation]\label{ex:steering}
For the simple case of a constant perturbation, the time shift of the fold is $\varphi_t=c^{\top}x$,
$\delta t_f=\varepsilon\,\|W^{-1}_{t_f}g\|\,\langle c,\hat u_{t_f}\rangle/\partial_tG^0$.
Perturbations acting along $\hat d$ have a  minor impact than perturbations acting along $\hat u$ by the factor
$\cos\Delta_{FS}$, bounded below by~\cref{prop:kantorovich}.
\end{example}

\section{Beyond the two classes scenario: active and remote masses in the perturbative regime}
\label{sec:remote}
In the previous sections we studied speciation events in a two-component distribution. As a matter of fact, this situation can
also be the local picture of a more complex distribution landscape. 
Indeed, in a hierarchical scenario, a single speciation event is the split of one cluster of classes into subclusters.
The analysis of Gaussian blurring processes~\cite{DamonBlurring95,Kuijper2005} and of multi-component Gaussian distributions under OU processes \cite{martacausin2026,CausinMarta2026} suggests that, in absence of symmetries, each speciation step is a two-way split, namely a fold, exactly as for the bi-component case. Namely, each step of the hierarchical speciation tree is locally the split of one group of classes into two subgroups.
By the time this split occurs, the remaining clusters have been separated from the group at an earlier, coarser step. We call active pair the two groups undergoing speciation and remote groups the other ones. As in~\cite{MarvinSitan24}, we assume that the clusters are well-separated, which in our settings means that the probability of the active pair to be classified as one of the remote clusters is small. In this picture, we can therefore consider the remote clusters as small perturbations of the two-component distribution given by the active pair. To this end, we partition the class labels into the \emph{active} group $A=\{\pm\}$ which is predominantly involved in the speciation event and a \emph{remote} group $R$ containing all the other classes. We set $\pi_A = \pi_+ + \pi_-$, $\pi_R = 1 - \pi_A$ and define the normalized clusters laws
\begin{equation}
p_0^A = \sum_{\kappa \in A} \dfrac{\pi_\kappa}{\pi_A}p_0(\cdot|\kappa), \quad \quad p_0^R = \sum_{\kappa \in R} \dfrac{\pi_\kappa}{\pi_R}p_0(\cdot|\kappa), \qquad \text{with} \quad p_0 = \pi_A p_0^A + \pi_R p_0^R. 
\end{equation}
We call $p_t^A$ and $p_t^R$ the evolution in time of $p_0^A$ and $p_0^R$ respectively, with associated scores $S_t^A,S_t^R$, Hessians $H_t^A,H_t^R$ and posteriors
$\gamma_t^A = \pi_A \dfrac{p_t^A}{p_t}$ and $\gamma_t^R = \pi_R \dfrac{p_t^R}{p_t}$.
\begin{definition}
We say that the clusters $A$ and $R$ are well-separated at the speciation point $(t_d,x_d)$ if $\gamma_{t_d}^R(x_d) \ll 1$.
\end{definition}
\begin{lemma}\label{lem:correction}
For every $t>0$ and $x\in\mathbb{R}^n$, define
  $\delta S^R_t := S_t - S^A_t $.
Then
\begin{equation}\label{eq:deltaSremote}
  \delta S^R_t = -\log\gamma^A_t
  =-\frac{\alpha_t}{\sigma_t^2}\,\gamma^R_t\,\bigl(m^A_t - m^R_t\bigr).
\end{equation}
\end{lemma}

\begin{proof}
Taking logarithms in the definition of $\gamma^A_t$,
$\log\gamma^A_t = \log\pi_A + \log p^A_t - \log p_t$, so
$\nabla\log\gamma^A_t = S^A_t - S_t = -\delta S^R_t$ and thus the first result in the Lemma.
Differentiating $p_t = \pi_A p^A_t + \pi_R p^R_t$ and dividing by $p_t$ gives
\begin{equation}    
  S_t = \frac{\pi_A\nabla p^A_t + \pi_R\nabla p^R_t}{p_t}
      = \gamma^A_t S^A_t + \gamma^R_t S^R_t,
      \label{eq:SR-SA}
\end{equation}
and, using $\gamma^A_t = 1-\gamma^R_t$, 
\begin{equation}
  \delta S^R_t = S_t - S^A_t
  = (\gamma^A_t - 1)\,S^A_t + \gamma^R_t S^R_t
  = \gamma^R_t\,\bigl(S^R_t - S^A_t\bigr).
\end{equation}
Since $S^G_t=(\alpha_t m^G_t - x)/\sigma_t^2$ for $G\in\{A,R\}$, 
\begin{equation}
  S^R_t - S^A_t = \frac{\alpha_t}{\sigma_t^2}\,\bigl(m^R_t - m^A_t\bigr).
\end{equation}
which substituted into \cref{eq:SR-SA} yields the second result in the Lemma.
\end{proof}

\begin{remark}
Notice that $\delta S^R_t$ is the correction that cluster $R$ induces on the cluster-$A$ score,
not a perturbation of $S^R_t$. It vanishes for very small $\gamma^R_t\approx 0$, that is for well-separated clusters. 
\end{remark}

\begin{remark}
Using~\cref{lem:tweedie} applied to $p_t^A$, we find that at any critical point $x_0$ of $S^A_t$ one has $\alpha_tm_A(x_0)=x_0$ and therefore
\begin{equation}\label{eq:rm-atcrit}
\delta S_t^R(x_0)=-\frac{\gamma_t^R(x_0)}{\sigma_t^2}\,\big(x_0-\alpha_t\,m_t^R(x_0)\big)
=\gamma_t^R(x_0)\,S_t^R(x_0).
\end{equation}    
\end{remark}
We can thus apply the perturbation study of~\Cref{sec:pertur},  considering the effect of the remote clusters as the perturbation $\delta S_t^R$ to the two-component score $S_t^A$. Since $\delta S_t^R = - \nabla \log \gamma_t^A$ is conservative, the attractors of the active pairs generative dynamics are preserved under small perturbations. These observations immediately lead to the following result by~\cref{cor:foldshift} and \cref{rem:LS}.
\begin{proposition}\label{prop:remote_time_shift}
Under the perturbation exerted by the remote clusters, at first order, the speciation time of the active pair is shifted by
\begin{equation}
t_d^\varepsilon - t_d \approx - \dfrac{\ip{u_f}{\delta S_t^R(x_d)}}{\alpha} = - \gamma_t^R(x_d) \dfrac{\ip{u_f}{S_t^R(x_d)}}{\alpha} .
\end{equation}
where $u_f$ is the soft mode direction of the active pair and $\alpha = \ip{u_f}{\partial_t S_t^A(x_d)|_{t=t_d}}$.
\end{proposition}

\section{Experiments: Fashion-MNIST dataset}
\label{sec:experiments}

We consider pairs of Fashion-MNIST classes. We reduce the images to $d=30$ principal components, which explain 82\% of the variance of the dataset.

\subsection{Empirical score}
We use here the empirical score $S_t(x)=(\alpha_t m_t(x)-x)/\sigma_t^2$, where $m_t(x)=\mathbb{E}[X_0\mid X_t=x]$.
\subsubsection{Test of the theoretical predictions}\label{sec:empirical_theoretical_test}
 We numerically locate and study the nature of the speciation points for several pairs of classes. Namely:
\begin{itemize}
\item[i)] we find the critical points of $p_t$
on a grid 
$t\in[10^{-3},4]$, traversed in reverse time. At each $t$ we look for the fixed points of $x\mapsto \alpha_t m_t(x)$, which are the zeroes of $S_t$, starting from a set of seeds $x_i$ selected from the two classes. Residuals smaller than $10^{-6}$ in relative distance
are identified, and convergence is refined by Newton's method. 
Mode-creating events are identified within the  grid intervals on which the number of maxima increases 
\item[ii)] 
for each of the points identified in the previous step, we check the degeneracy condition by~\cref{prop:soft-dir}, namely we 
locate a saddle-node bifurcation by solving the Moore-Spence system \cite{An2008ExtendedME}
\begin{equation}
S_t(x)=0, \qquad 
H_t(x)\,v=0, \qquad 
\|v\|^2-1=0        
\label{eq:MooreSpence}
\end{equation}
for $(x,t,v)\in\mathbb{R}^{2n+1}$ by damped Newton iterations
with guess for $v$ given by the eigenvector  
of $H_t$ corresponding to
the highest eigenvalue.
The Jacobian is computed exactly by forward-mode automatic differentiation. The iterative procedure is stopped when the residuals are below $10^{-11}$ in relative norm.
This procedure yields $(x_d,t_d)$ and the soft mode direction $u_d=v$. Notice
that one can actually check a-posteriori whether the
points identified in (ii) are fold bifurcations by 
computing $\partial_t S_t(x_d)$ and $\nabla^3\log p_{t_d}(x_d)[u_d,u_d,u_d]$ using automatic differentiation
(we refer to~\cite{martacausin2026} for a detailed discussion)
\item[iii)] once detected the saddle-node bifurcation, we verify if $\omega_{t^*}(x^*)=1$ as per~\cref{prop:soft-dir}. We also compute the Fisher-Soft mode misalignement angle and we compare it with the theoretic lower bound given in~\cref{prop:kantorovich}. 
\end{itemize}

\smallskip

\begin{figure}
    \centering
    \includegraphics[width=.9\linewidth]{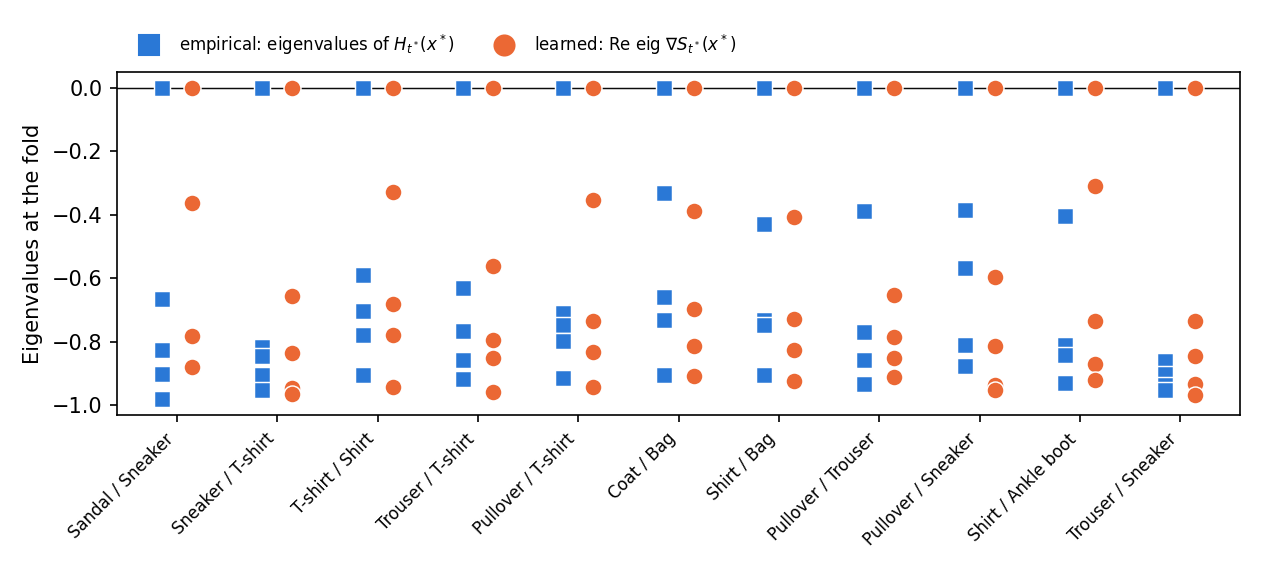}
    \caption{Top eigenvalues (in the segment $[-1,0]$) of several pairs for the empirical (blue squares) and learned (orange dots) score. For the learned score, $\nabla S_t$ is not symmetric and we considered the right eigenvalues. In both cases the top eigenvalue of each pair is very close to zero.}
    \label{fig:spectrum-empirical-learned}
\end{figure}

\begin{figure}
    \centering
    \includegraphics[width=0.8\linewidth]{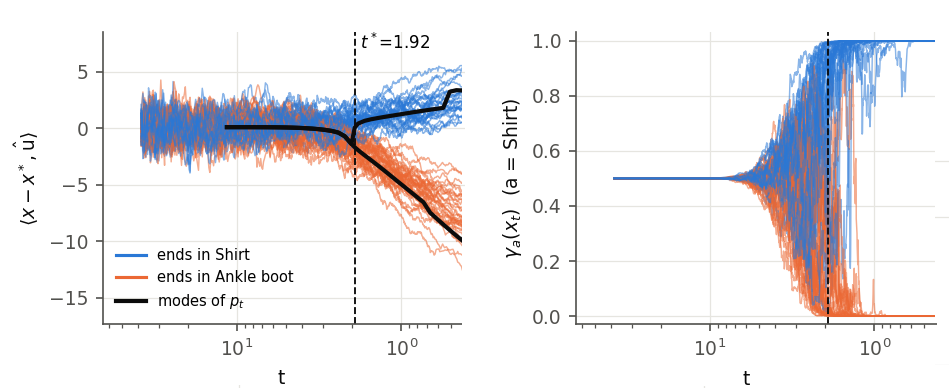}
    \caption{Left panel: simulation of a few paths for the pair Shirt/Ankle boot. Here $t$ is the forward time, running from right to left (log scale). Only the projection on the critical direction is shown. The Shirt and Ankle boot classes speciate at $t^* \approx 1.92$. Right panel: Evolution in time of the posterior $\gamma_a(x_t), a=\text{Shirt}$, the probability of a point on a certain path to end in the Shirt class. Notice that at the speciation time (dashed line) most of the paths are already committed to a target.}
    \label{fig:paths_6_9}
\end{figure}

\begin{figure}
    \centering
    \includegraphics[width=0.8\linewidth]{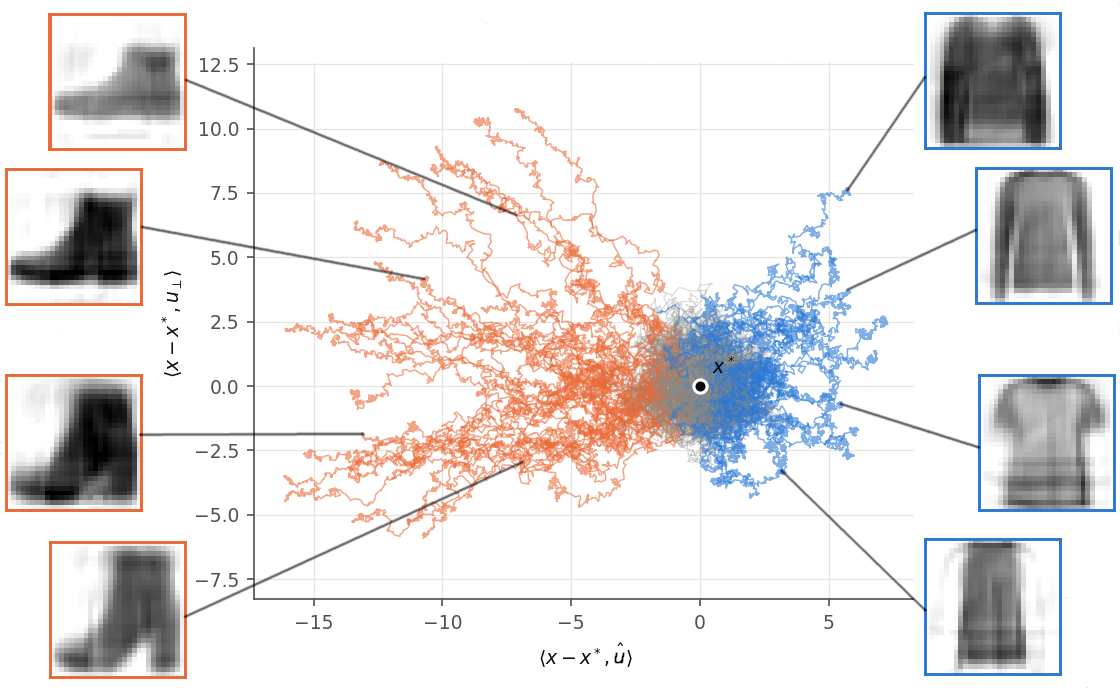}
    \caption{2D projection of a few paths from $t=20$ to $t=10^{-3}$ and their corresponding images. The x-axis is the critical direction $\hat{u}$; the y-axis is perpendicular to the critical direction. At the beginning of the generative process (grey) the unspeciated paths are in proximity of the maximum point of the initial Gaussian distribution. The speciation point $x^*$ (black dot) lies in this region. After speciation, paths move away from this region towards their targets (orange/blue paths).}
    \label{fig:plane_6_9}
\end{figure}

\begin{figure}
    \centering
    \includegraphics[width=.9\linewidth]{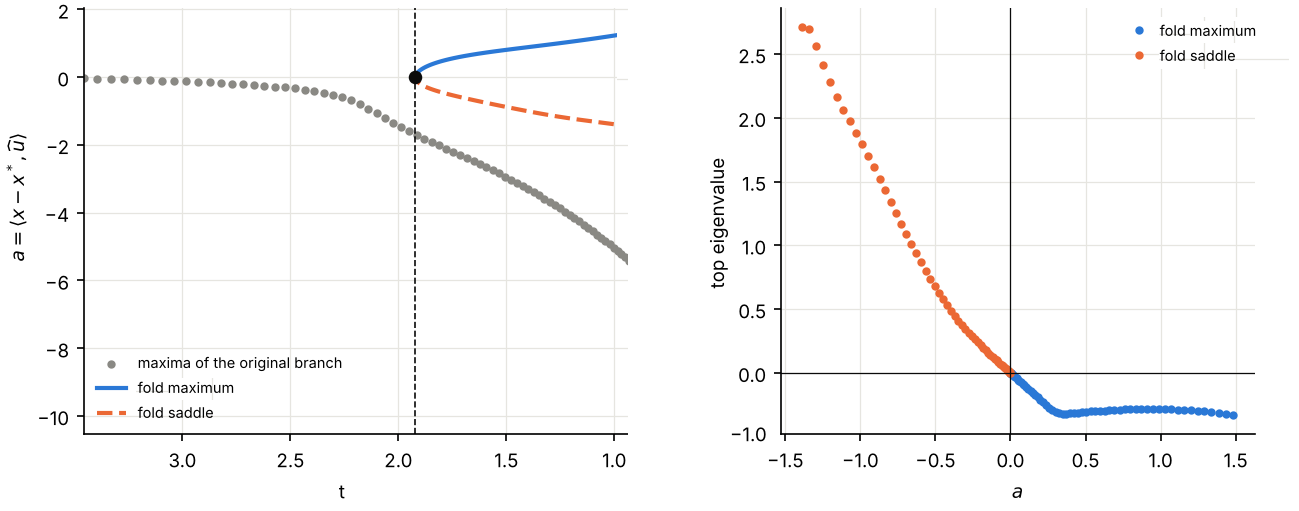}
    \caption{Left panel: Bifurcation diagram of the zeroes of the score on the critical direction $a=\ip{x-x^*}{\hat{u}}$. At $t^* = 1.92$ a new branch is born via a saddle-node. Since at $t^*$ we have $\gamma_{Shirt} = 0.05$ on the original branch and $\gamma_{Shirt} = 0.71$ on the degenerate critical point $x_c$ of the fold, $t^* = 1.92$ is the speciation time between the two classes. Right panel: Top eigenvalue $\mu_1$ of the Hessian on the two branches of the fold: $\mu_1$ is null at the degenerate critical point, positive on the saddle points (orange) and negative on the newborn maxima of $p_t$ (blue).}
    \label{fig:fold_shirt_ankle_boot}
\end{figure}

\noindent In~\cref{fig:spectrum-empirical-learned} we show  
(blue squares) the top eigenvalues
of $H_t$ at the speciation points for  
the considered pairs in the Fashion-MNIST dataset.  
For each pair, the highest eigenvalue is close to zero and it is separated by a gap
of the order $10^{-1}$ from the others, 
confirming that the kernel of the Hessian at the speciation point is one-dimensional. 
A few paths of the reverse SDE for the pairs Shirt/Ankle boot are depicted in~\cref{fig:paths_6_9} and~\cref{fig:plane_6_9}. 
The bifurcation diagram for this pair is depicted in~\cref{fig:fold_shirt_ankle_boot}.
A complete overview of the results is reported in~\cref{tab:empirical_results} and, namely, we find that: 
\begin{itemize}
\item[a)] At a speciation event the degeneracy condition in~\cref{cor:degenerate} is numerically satisfied.
\item[b)] The Fisher and the soft-mode directions are not collinear. For most of the pairs the angle $\Delta_{FS}$ between the two directions is is non-negligible.
\item[c)] The lower bound on $\cos \Delta_{FS}$ given by~\cref{prop:kantorovich} is in agreement with the numerical outcomes for every pair.
\end{itemize}

\begin{table}[!h]
\centering
\small
\setlength{\tabcolsep}{4pt}
\begin{tabular}{lccccc}
\begin{tabular}{lcccccc}
\toprule
Class pair
& $|1-\omega_{t^*}|$
& $t^*$
& $\Delta_{FS}$
& $\cos\Delta_{FS}$
& Kantorovich bound 
& FS Ratio
\\
\midrule
T-shirt / Shirt        & $1.78\cdot10^{-11}$ & 1.454 & $59.75^\circ$ & 0.504 & 0.278 & 1.985 \\
Trouser / T-shirt      & $5.55\cdot10^{-15}$ & 1.586 & $49.27^\circ$ & 0.652 & 0.511 & 1.533 \\
Trouser / Sneaker      & $4.44\cdot10^{-16}$ & 2.210 & $3.67^\circ$  & 0.998 & 0.996 & 1.002 \\
Pullover / T-shirt     & $1.11\cdot10^{-15}$ & 1.622 & $55.28^\circ$ & 0.570 & 0.455 & 1.756 \\
Pullover / Trouser     & $9.99\cdot10^{-16}$ & 1.542 & $16.47^\circ$ & 0.959 & 0.860 & 1.043 \\
Pullover / Coat        & $2.66\cdot10^{-15}$ & 1.518 & $59.58^\circ$ & 0.506 & 0.315 & 1.975 \\
Pullover / Shirt       & $2.94\cdot10^{-13}$ & 1.225 & $7.24^\circ$  & 0.992 & 0.870 & 1.008 \\
Pullover / Sneaker     & $2.30\cdot10^{-13}$ & 1.584 & $41.76^\circ$ & 0.746 & 0.074 & 1.341 \\
Coat / Shirt           & $1.11\cdot10^{-15}$ & 1.640 & $46.79^\circ$ & 0.685 & 0.400 & 1.461 \\
Coat / Bag             & $2.78\cdot10^{-15}$ & 1.755 & $36.36^\circ$ & 0.805 & 0.728 & 1.242 \\
Sandal / Sneaker       & $1.00\cdot10^{-13}$ & 1.199 & $60.96^\circ$ & 0.485 & 0.193 & 2.060 \\
Shirt / Bag            & $8.88\cdot10^{-16}$ & 1.700 & $34.70^\circ$ & 0.822 & 0.717 & 1.216 \\
Shirt / Ankle boot     & $1.89\cdot10^{-15}$ & 1.921 & $4.21^\circ$  & 0.997 & 0.903 & 1.003 \\
Sneaker / T-shirt      & $1.11\cdot10^{-15}$ & 2.014 & $26.68^\circ$ & 0.894 & 0.836 & 1.119 \\
Sneaker / Ankle boot   & $8.66\cdot10^{-14}$ & 1.468 & $14.55^\circ$ & 0.968 & 0.846 & 1.033 \\
\bottomrule
\end{tabular}
\end{tabular}
\caption{Fashion-MNIST modal speciation. For each pair of classes at the speciation time $t^\ast$ the theoretical condition $\omega_t=1$ is numerically satisfied, in accordance with~\cref{cor:degenerate}. The Fisher-Soft mode misalignment angle $\Delta_{FS}$ is significantly greater than zero for all pairs except Trouser/Sneaker and Shirt/Ankle boot. The Kantorovich bound as per~\cref{prop:kantorovich} is always satisfied.} 
\label{tab:empirical_results}
\end{table}

\subsection{Learned score}

We consider the same numerical experiment using a score $S^L_t$ learned
via a simple smooth neural network.
For a well-trained network with small asymmetry, we expect the learned score to be very close to the empirical one. 
The folds are located using the same procedure we used for the empirical score case, with a few caveats:
\begin{itemize}
    \item[i)] In general, for a non-gradient score, no density function exists for which the zeros we identified correspond to maxima.
    \item[iia)] The matrix $H^L_t=\nabla S^L_t$ is not symmetric. The vector $v$ solution of system~\cref{eq:MooreSpence} in this case is is the right null vector. The left null vector is computed afterwards from the SVD of~$H^L_t$. 
    \item[iib)] We cannot compute $\nabla^3\log p_{t_d}(x_d)[u_d,u_d,u_d]$ since we do not know $p_t$. However, assuming that the learned score is close to the empirical one, we can assume that $S_t^L \approx \nabla p_t$ and then we check wether $\nabla^2 S^L_{t_d}(x_d)[u_d,u_d,u_d] \neq 0$.
    \item[iii)] We measure the Fisher-Soft mode misalignment using the right null eigenvector of $H^L$.
\end{itemize}
In~\cref{tab:res} we compare  the speciation times for the learned score with those found with the empirical score. Figure~\ref{fig:spectrum-empirical-learned} shows the top eigenvalues for the empirical and learned scores, revealing that also for the latter the (right) kernel of $\nabla S_t$ is one-dimensional.

\begin{table}[!h]
\centering
\small
\setlength{\tabcolsep}{4pt}
\begin{tabular}{lccccc}
\begin{tabular}{lcccccc}
\toprule
Class pair
& $t^*_{empirical}$
& $t^*_{learned}$
& $\delta t^*$
\\
\midrule
Sandal / Sneaker   & 1.199 & 0.977 & $-0.222$ \\
Sneaker / T-shirt  & 2.014 & 2.027 & $+0.013$ \\
T-shirt / Shirt    & 1.454 & 1.634 & $+0.180$ \\
Trouser / T-shirt  & 1.586 & 1.893 & $+0.307$ \\
Pullover / T-shirt & 1.622 & 1.632 & $+0.010$ \\
Coat / Bag         & 1.755 & 1.877 & $+0.122$ \\
Shirt / Bag        & 1.700 & 1.839 & $+0.140$ \\
Pullover / Trouser & 1.542 & 1.730 & $+0.188$ \\
Shirt / Ankle boot & 1.921 & 2.029 & $+0.108$ \\
Trouser / Sneaker  & 2.210 & 2.185 & $-0.026$ \\
\bottomrule
\end{tabular}
\end{tabular}
\caption{Speciation times for the empirical and learned score.} 
\label{tab:res}
\end{table}

\subsection{Modal leverage}

\begin{figure}
    \centering
    \includegraphics[width=1.\linewidth]{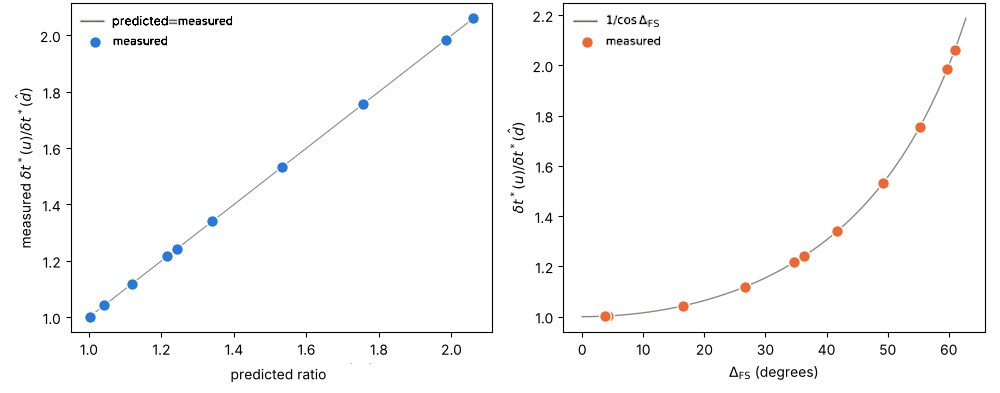}
    \caption{Left panel: Measured vs predicted time-shift ratios the pairs of classes in~\ref{tab:modal_leverage_empirical}. Right panel: Measured time-shift ratio (orange dots) vs $1/\cos \Delta$ for the pairs of classes in Table~\ref{tab:modal_leverage_empirical}. In both cases the numerical results are in excellent agreement with the theoretical predictions (grey line).}
    \label{fig:modal_leverage_empirical}
\end{figure}

\begin{figure}
    \centering
    \includegraphics[width=.5\linewidth]{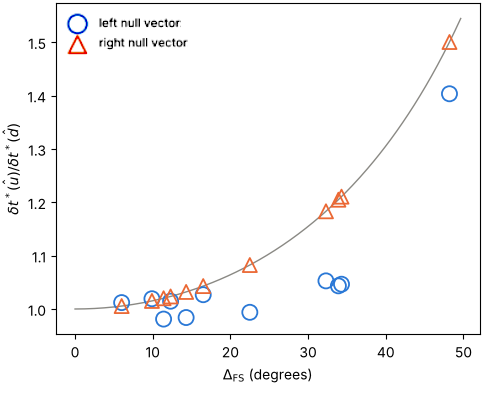}
    \caption{Leverage ratio vs misalignment angle $\Delta_{FS}$ for right (orange triangles) and left (blue dots). The orange triangles sit on the $1/\cos \Delta_{FS}$ curve by construction, since $\Delta_{FS}$ measures the angle between the right vector and the Fisher direction. Since $\nabla S_t$ is not symmetric, the left-vector FS ratio departs from this curve.}
    \label{fig:modal_leverage_learned}
\end{figure}

We now test the time-shift formula~\eqref{eq:ls-time-shift}, beginning with the empirical score scenario. We consider projections of the form $\widetilde S_t = S_t(x) + \varepsilon v$, with $v \in {\hat u, \hat d}$, $\|v\|$ and $u$ oriented so that $\ip{\hat u}{\hat d}>0$. As per Example~\ref{ex:steering}, we expect that perturbations acting along the Fisher direction $\hat d$ have a minor impact than perturbations acting along the soft-mode direction $\hat{u}$ by a factor $\cos \Delta_{FS}$. In Table~\ref{tab:modal_leverage_empirical} and Figure~\ref{fig:modal_leverage_empirical} we report our results with $\varepsilon = 10^{-3}$ for the empirical score. In agreement with the theoretical predictions, the soft-mode direction $\hat{u}$ becomes increasingly more effective at shifting the speciation time as $\Delta_{\mathrm{FS}}$ grows. 
For the learned score, since $\nabla S_t$ is not symmetric, the results depends on the choice of the right ($\hat r$) or left ($\hat l$) null vector as the vector $\hat{u}$ spanning the kernel. We denote with $\Delta$ the angle between the right vector and the Fisher direction and we study the effect of a perturbation along the right and left eigenvectors. The results are reported in Table~\ref{tab:modal_leverage_learned} and Figure~\ref{fig:modal_leverage_learned}.

\begin{table}[t]
  \centering
  \small
  \begin{tabular}{lcrrrcc}
    \toprule
    Pair & $t^*$ & $\Delta$
      & $\mathrm{d}t^*/\mathrm{d}\varepsilon\,\big|_{\hat u}$
      & $\mathrm{d}t^*/\mathrm{d}\varepsilon\,\big|_{\hat d}$
      & FS ratio (measured) & $1/\cos\Delta$ \\
    \midrule
    Sandal / Sneaker   & 1.199 & $61.0^\circ$ & $0.3010$  & $0.1461$  & 2.060 & 2.060 \\
T-shirt / Shirt    & 1.454 & $59.8^\circ$ & $4.761$   & $2.398$   & 1.986 & 1.985 \\
Pullover / T-shirt & 1.622 & $55.3^\circ$ & $-2.694$  & $-1.534$  & 1.756 & 1.756 \\
Trouser / T-shirt  & 1.586 & $49.3^\circ$ & $-2.053$  & $-1.339$  & 1.533 & 1.533 \\
Pullover / Sneaker & 1.584 & $41.8^\circ$ & $17.63$   & $13.12$   & 1.343 & 1.341 \\
Coat / Bag         & 1.755 & $36.4^\circ$ & $-0.6936$ & $-0.5585$ & 1.242 & 1.242 \\
Shirt / Bag        & 1.700 & $34.7^\circ$ & $-0.9161$ & $-0.7532$ & 1.216 & 1.216 \\
Sneaker / T-shirt  & 2.014 & $26.7^\circ$ & $-1.605$  & $-1.434$  & 1.119 & 1.119 \\
Pullover / Trouser & 1.542 & $16.5^\circ$ & $0.9751$  & $0.9350$  & 1.043 & 1.043 \\
Shirt / Ankle boot & 1.921 & $4.2^\circ$  & $1.009$   & $1.006$   & 1.003 & 1.003 \\
Trouser / Sneaker  & 2.210 & $3.7^\circ$  & $1.381$   & $1.379$   & 1.002 & 1.002 \\
    \bottomrule
  \end{tabular}
  \caption{Shift of the speciation time and FS ratio of the empirical score under the perturbation $S_t+\varepsilon v$ with
    $v=\hat u$ (kernel direction of the Hessian at the fold) or $v=\hat d$ (Fisher direction) and $\varepsilon = 10^{-3}$ for a few FMNIST pairs. The measured FS ratios are in excellent agreement with the theoretical predictions.}
  \label{tab:modal_leverage_empirical}
\end{table}

\begin{table}[t]
  \centering
  \small
  \begin{tabular}{lcrcc}
    \toprule
    Pair & $t^*$ & $\Delta_{FS}$
      & FS ratio ($\hat{l}$)
      & FS ratio ($\hat{r}$) \\
    \midrule
    Sandal / Sneaker        & 0.777 & $48.2^\circ$ & 1.4033 & 1.5003 \\
    Pullover / T-shirt      & 1.632 & $34.3^\circ$ & 1.0464 & 1.2105 \\
    Coat / Bag              & 1.877 & $33.9^\circ$ & 1.0434 & 1.2048 \\
    Shirt / Bag             & 1.839 & $32.3^\circ$ & 1.0527 & 1.1831 \\
    T-shirt / Shirt         & 1.634 & $22.5^\circ$ & 0.9938 & 1.0824 \\
    Shirt / Ankle boot      & 2.029 & $16.5^\circ$ & 1.0268 & 1.0429 \\
    Pullover / Trouser      & 1.930 & $14.3^\circ$ & 0.9840 & 1.0320 \\
    Pullover / Sneaker      & 1.969 & $12.3^\circ$ & 1.0146 & 1.0235 \\
    Trouser / T-shirt       & 1.893 & $11.4^\circ$ & 0.9811 & 1.0201 \\
    Sneaker / T-shirt       & 2.027 &  $9.9^\circ$ & 1.0192 & 1.0151 \\
    Trouser / Sneaker       & 2.185 &  $6.0^\circ$ & 1.0120 & 1.0055 \\
    \bottomrule
  \end{tabular}
  \caption{FS ratio of the learned score under the perturbation $S_t+\varepsilon v$ with $v=\hat r, \hat{l}$ (right/left null vector of $\nabla S_t$ at the fold) or $v=\hat d$ (Fisher direction),
    for the same FMNIST pairs as in Table~\ref{tab:modal_leverage_empirical}. $\Delta$ is the angle between $\hat r$
    and $\hat d$. Since $\nabla S_t$ is not symmetric, the first-order prediction of the ratio depends on the null
    vector used.}
  \label{tab:modal_leverage_learned}
\end{table}

\subsection{Remote masses}
Here, we investigate the perturbative regime of ~\Cref{sec:remote}, assessing the validity of the remote mass assumptions and numerically verifying the time-shift formula in~\cref{prop:remote_time_shift}. In our numerical experiments, we consider several active pairs, each coupled with a remote mass corresponding to a class from FMNIST. We report our results in~\cref{tab:remote-fold-shift}. As expected, the theoretical prediction for the time shift induced by the remote mass closely matches the measured value when the remote mass is sufficiently well separated from the active pair, namely, if $\gamma_R \approx 0$. We also observe that the time shift is negative for most active pairs, suggesting that the presence of the remote mass delays modal speciation in backward time.
\begin{table}[t]
\centering
\small
\begin{tabular}{llrrrr}
\toprule
Active pair & Remote mass & $\gamma_R$ & $\Delta t^*$ (pred.) & $\Delta t^*$ (meas.) \\
\midrule
T-shirt/top--Shirt      & Trouser     & $0.0148$ & $-0.079$ & $-0.059$ \\
Trouser--T-shirt/top    & Ankle boot  & $0.0005$ & $-0.002$ & $-0.002$ \\
Trouser--Sneaker        & Dress       & $0.3295$ & $0.118$  & ---      \\
Pullover--T-shirt/top   & Coat        & $0.0676$ & $-0.129$ & $-0.100$ \\
Pullover--Trouser       & Bag         & $0.0952$ & $0.009$  & $0.027$  \\
Pullover--Sneaker       & T-shirt/top & $0.0559$ & $-0.905$ & $-0.190$ \\
Coat--Bag               & Dress       & $0.0202$ & $-0.031$ & $-0.027$ \\
Shirt--Bag              & Sandal      & $0.0724$ & $-0.117$ & $-0.110$ \\
Shirt--Ankle boot       & Trouser     & $0.1821$ & $0.145$  & ---      \\
Sneaker--T-shirt/top    & Pullover    & $0.2395$ & $-0.185$ & $-0.393$ \\
Sneaker--Ankle boot     & Pullover    & $0.0006$ & $-0.002$ & $-0.002$ \\
\bottomrule
\end{tabular}
\caption{Predicted vs. measured shift of the fold time for Fashion-MNIST class pairs with a remote mass. Dashes mark pairs where the fold was lost (Trouser--Sneaker with remote mass Dress and Shirt--Ankle boot with remote mass Trouser). Notice that for these pairs $\gamma_R$ is not close to zero, therefore the perturbative regime is not valid anymore.}
\label{tab:remote-fold-shift}
\end{table}

\subsection{Hessian degeneracy and intraclass speciations}
\begin{figure}
    \centering
    \includegraphics[width=1.\linewidth]{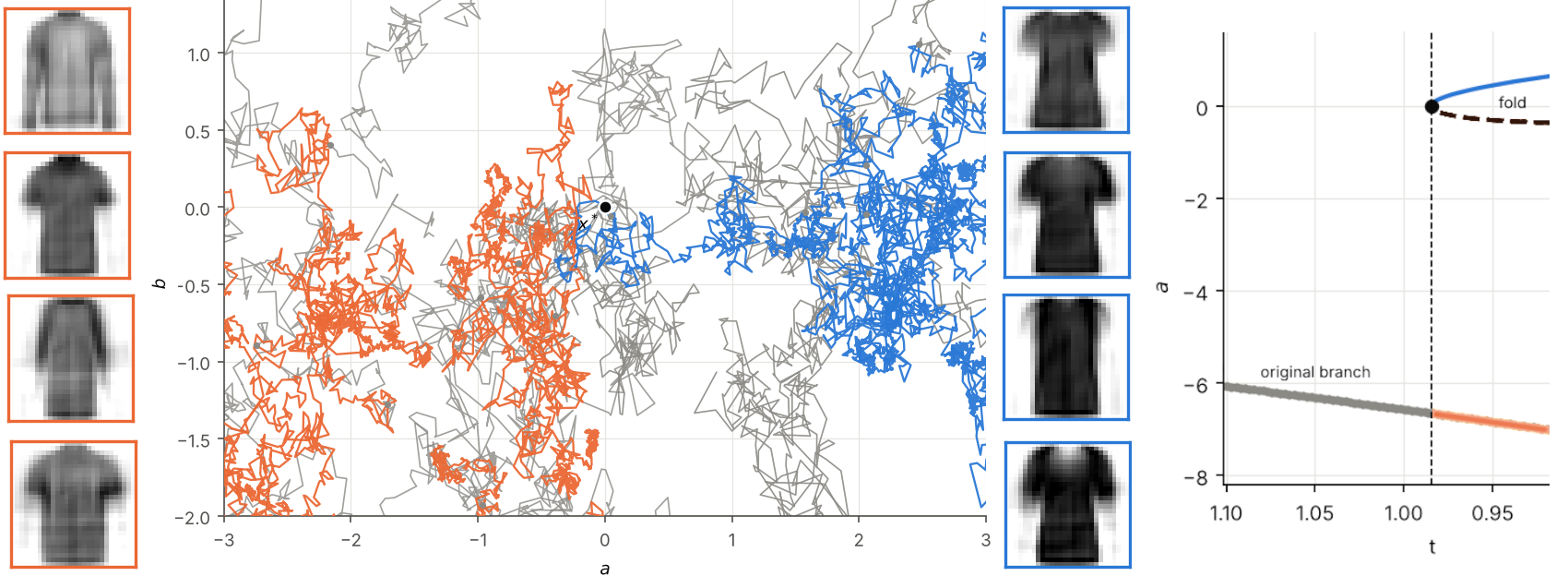}
    \caption{Left: Two-dimensional projection of reverse-time paths with  empirical score for the Shirt/ Ankle boot pair near the Shirt subspeciation at $t^*=0.985$. The a-axis is the critical Hessian direction at the subspeciation time $t=0.985$. The b-axis is the direction connecting the Shirt/Ankle boot interclass speciation point with the new Shirt intraclass speciation point. The black dot marks the position of the Shirt interclass bifurcation point. Paths are drawn in grey before the subspeciation and in color afterwards according to the mode they end up in (blue or orange, see right panel for reference). Near the speciation time, the critical direction  separates the two branches: blue paths move to $a>0$ and orange paths stay at $a<0$. The final images show that blue paths end on dark shirts, while orange paths end on lighter, long-sleeved ones. Right: Bifurcation diagram of the Shirt subspeciation. The orange branch corresponds to the continuation of the original shirt branch, whereas the blue branch emerges from the fold.}
    \label{fig:shirt_subspeciation}
\end{figure}

We conclude our numerical experiments observing that
Figure~\ref{fig:plane_6_9} suggests that during the generative phase further sub-speciations emerge after the initial Shirt/Ankle boot speciation, corresponding to increasingly finer-grained intra-class features. 
Namely, the Ankle boot paths appear to form at least two distinct clusters: the bottom-left cluster, characterised by the presence of a heel, and the upper cluster, consisting of flat boots. These subspeciations are not captured by the posterior distribution which depends on the labels.  Within the Shirt class, the model may distinguish between different visual features, such as the presence of the sleeves or the color of the body of the garment, without them being assigned to separate classes by the posterior. While the results of Sections~\ref{sec:Gaussianpair} and~\ref{sec:general} -  which rely explicitly on the posterior distribution - are not directly applicable,  nevertheless it is worth investigating whether the Hessian degeneracy is a signature of the emergence of new modes associated with fine-grained features. To this end, we follow the same procedure employed in ~\Cref{sec:empirical_theoretical_test} to locate the formation of new modes after the class speciation time reported in~\cref{tab:empirical_results}. For the Shirt/Ankle boot pair, we consider a sub-speciation  happening at $t=0.985$ in the Shirt class (see~\cref{fig:shirt_subspeciation}): the Hessian displays a further degenerate point in a direction different than the one corresponding to the class speciation. Two branches are formed, separated along the degeneracy direction: shirts with dark body/light colored sleeves and shirts with gray body and long sleeved shirts. 

\smallskip

\noindent The scenario that emerges from these observations, in accordance with hierarchical speciation pictures discussed in \cite{SclocchiPhase2025,Achilli2026},  is rather complex and deserves more research work.

\section{Conclusions}
\label{sec:conclusions}

In this work we have studied the local mechanisms underlying density-mode speciation in diffusion models, viewing each event as a change in the critical-point structure of a two-component mixture. This perspective accommodates both the separation of distinct classes and the finer hierarchical subdivision of a class into feature-defined subpopulations. We used the locus of the 
critical points of the density score, 
the ridgeline, as the mathematical tool
to reduce speciation along a scalar direction.  
We took inspiration from two-component Gaussian mixtures: in this case the
ridgeline equation has an explicit expression obtained as the solution of a consistency equation. The rank-one structure of the density Hessian, connected to the local Fisher information, further implies that at most one direction can become soft. At a degenerate point, this direction is tangent to the ridgeline. For general two-component distributions, an analogous conclusion holds under the positivity assumption on the within-class curvature matrix.

\medskip

\noindent Equipped with these results, we have examined how perturbations of the score affect a fold speciation event. The first-order shift in speciation time depends on the perturbation projected onto the soft direction. Consequently, the direction that most effectively shifts the event need not coincide with the Fisher direction, which is normal to the classifier decision boundary. Their misalignment is controlled by the conditioning of the within-class matrix. This analysis also provides a local framework for treating additional mixture components as remote masses perturbing an active pair, provided their contribution is sufficiently small.

\section*{Acknowledgments}
This research has been partially performed in the framework of the GNCS Project 
\textit{``Oltre il gradiente deterministico: a\-na\-li\-si di dinamiche stocastiche per funzioni non convesse"}, CUP: E53C25002010001. 
Part of the computational resources were provided by the INDACO Platform, a project of High Performance Computing of the University of Milan ({\tt https://www.indaco.unimi.it/}).

\bibliographystyle{siamplain}
\bibliography{bibliography}

\end{document}